\documentclass[12pt]{article}
\usepackage{amsmath,amsfonts,amssymb,amsthm,enumitem}
\input amssym.def
\usepackage[a4paper,top=2cm,bottom=2cm,left=2.6cm,right=2.6cm]{geometry}
\usepackage[hidelinks]{hyperref}
\allowdisplaybreaks

\numberwithin{equation}{section}
\begin{document}
	\def \Z{\Bbb Z}
	\def \C{\Bbb C}
	\def \R{\Bbb R}
	\def \Q{\Bbb Q}
	\def \N{\Bbb N}
	
	\def \A{{\mathcal{A}}}
	\def \D{{\mathcal{D}}}
	\def \E{{\mathcal{E}}}
	\def \E{{\mathcal{E}}}
	\def \H{\mathcal{H}}
	\def \S{{\mathcal{S}}}
	\def \wt{{\rm wt}}
	\def \tr{{\rm tr}}
	\def \span{{\rm span}}
	\def \Res{{\rm Res}}
	\def \Der{{\rm Der}}
	\def \End{{\rm End}}
	\def \Ind {{\rm Ind}}
	\def \Irr {{\rm Irr}}
	\def \Aut{{\rm Aut}}
	\def \GL{{\rm GL}}
	\def \Hom{{\rm Hom}}
	\def \mod{{\rm mod}}
	\def \ann{{\rm Ann}}
	\def \ad{{\rm ad}}
	\def \rank{{\rm rank}\;}
	\def \<{\langle}
	\def \>{\rangle}
	
	\def \g{{\frak{g}}}
	\def \h{{\hbar}}
	\def \k{{\frak{k}}}
	\def \sl{{\frak{sl}}}
	\def \gl{{\frak{gl}}}
	
	\def \be{\begin{equation}\label}
		\def \ee{\end{equation}}
	\def \bex{\begin{example}\label}
		\def \eex{\end{example}}
	\def \bl{\begin{lem}\label}
		\def \el{\end{lem}}
	\def \bt{\begin{thm}\label}
		\def \et{\end{thm}}
	\def \bp{\begin{prop}\label}
		\def \ep{\end{prop}}
	\def \br{\begin{rem}\label}
		\def \er{\end{rem}}
	\def \bc{\begin{coro}\label}
		\def \ec{\end{coro}}
	\def \bd{\begin{de}\label}
		\def \ed{\end{de}}
	
	\newcommand{\m}{\bf m}
	\newcommand{\n}{\bf n}
	\newcommand{\nno}{\nonumber}
	\newcommand{\nord}{\mbox{\scriptsize ${\circ\atop\circ}$}}
	\newtheorem{thm}{Theorem}[section]
	\newtheorem{prop}[thm]{Proposition}
	\newtheorem{coro}[thm]{Corollary}
	\newtheorem{conj}[thm]{Conjecture}
	\newtheorem{example}[thm]{Example}
	\newtheorem{lem}[thm]{Lemma}
	\newtheorem{rem}[thm]{Remark}
	\newtheorem{de}[thm]{Definition}
	\newtheorem{hy}[thm]{Hypothesis}
	\makeatletter \@addtoreset{equation}{section}
	\def\theequation{\thesection.\arabic{equation}}
	\makeatother \makeatletter
	\newcommand{\corrfootnote}{\footnotemark[0]} 
	\renewcommand{\thefootnote}{\fnsymbol{footnote}} 

	\begin{center}
		{\Large \bf Twisted Verlinde Formulae for
			$C_p\times C_p$ Orbifolds of Vertex Operator Algebras}
	\end{center}
	
	\begin{center}
		{Wenbin Jiang \\
			Department of Mathematics \\
			Shanghai University, Shanghai 200444, China \\
			E-mail address: jiangwenbin8899@163.com}
	\end{center}
	
	\begin{center}
		{Jiancai Sun\footnote[1]{Corresponding author.} \\
			Department of Mathematics and Newtouch Center for Mathematics \\
			Shanghai University, Shanghai 200444, China \\
			E-mail address: jcsun@shu.edu.cn}
	\end{center}

	\begin{abstract}
		Let $V$ be a simple, rational, $C_2$-cofinite and self-dual vertex
		operator algebra of CFT type, and let $G\cong C_p\times C_p$ be
		an automorphism group of $V$, where $p$ is prime.
		We establish twisted Verlinde formulae expressing fusion
		coefficients among twisted $V$-modules in terms of orbifold
		$S$-matrix entries and scalar factors.
		As an application, we compute all fusion rules associated with a Klein four-subgroup
		of the automorphism group of the rank-one lattice vertex operator
		algebra $V_{\mathbb{Z}\alpha}$ with
		$\langle\alpha,\alpha\rangle=2$, recovering the quaternion
		group $Q_8$ under fusion.
	\end{abstract}

	\section{Introduction}
	
	The relation between fusion rules and modular transformations was
	first formulated by E.~Verlinde in rational conformal field theory
	\cite{v}. For vertex operator algebras, Zhu established the modular
	invariance of characters \cite{z}, and Huang proved the Verlinde
	conjecture \cite{h1} and the rigidity and modularity of vertex tensor
	categories \cite{h2}. These results express fusion coefficients in
	terms of the modular $S$-matrix. Modular methods also play an
	important role in the study of effective central charges and the
	structure of rational vertex operator algebras \cite{dm}.
	
	Let $V$ be a vertex operator algebra and $G$ be a finite subgroup
	of $\operatorname{Aut}(V)$. Orbifold theory studies the fixed-point
	subalgebra $V^G$ together with the $g$-twisted $V$-modules for
	$g\in G$. The operator algebras of orbifold models were studied
	in conformal field theory in \cite{dvvv}. In the setting of vertex
	operator algebras, Dong, Li and Mason developed the theory of
	twisted representations \cite{dlm} and established the modular
	invariance of twisted trace functions \cite{dlm3}. The coefficients
	of their transformation under $\tau\mapsto -\frac{1}{\tau}$ form the
	$S$-matrix in the orbifold theory. The corresponding modular group
	representation was further shown to satisfy a congruence property
	\cite{dr}.
	
	An essential step in studying orbifold fusion rules is to relate
	twisted $V$-modules to modules for $V^G$. An irreducible twisted
	module $M$ carries a projective action of its stabilizer $G_M$,
	and its decomposition as a $V^G$-module is indexed by irreducible
	representations of the associated twisted group algebra
	\cite{dy,mt}. The classification of irreducible modules in
	orbifold theory and the relation between the $S$-matrix of $V^G$
	and the $S$-matrix in the orbifold theory were studied in
	\cite{drx1,drx2}. Together with the $C_2$-cofiniteness of cyclic
	fixed-point subalgebras \cite{m} and the regularity results for
	solvable automorphism groups \cite{cm}, these results provide
	a basis for deriving twisted fusion rules from the Verlinde formula for $V^G$.
	
	The algebraic theory of generalized vertex algebras and relative
	vertex operators was developed in \cite{dle}. Twisted intertwining
	operators were introduced in \cite{xxp} and extended to
	automorphisms that need not commute in \cite{h3}. Using the theory
	of algebra objects and vertex operator algebra extensions
	\cite{ko,hkl,ckm}, the existence and associativity of fusion
	products among twisted modules for finite abelian automorphism
	groups were established in \cite{dlxy}. The categorical approach
	to orbifolds and equivariantization was developed in
	\cite{k1,k2,kir-equiv,mc}. Crossed categories also arise naturally
	in homotopy quantum field theory \cite{t}, and a Verlinde formula
	for crossed modular fusion categories was established in
	\cite{dem}.
	
	An early twisted analogue of the Verlinde formula appeared in
	the study of Wess--Zumino--Witten orbifolds associated with
	involutions \cite{bfs}. For vertex operator algebras, a twisted
	Verlinde formula was established for cyclic automorphism groups
	of prime order in \cite{dl} and extended to cyclic groups of
	arbitrary finite order in \cite{js}. Permutation orbifolds
	provide explicit examples of twisted fusion. The construction
	of permutation-twisted modules, the corresponding $S$-matrices,
	and their fusion products were studied in \cite{bdm},
	\cite{dxy}, and \cite{dlxy,dxy2}, respectively.
	
	In this paper, we establish twisted Verlinde formulae for
	automorphism groups $G\cong C_p\times C_p$, where $p$ is prime.
	A first difficulty is that the projective action of $G$ on
	a $G$-stable irreducible untwisted module may have a nontrivial
	$2$-cocycle class. Indeed, by \cite{ka,da}, we have
	\(H^2(G,\mathbb C^\times)\cong C_p.\)
	For irreducible $g$-twisted modules with $g\neq1$, we prove
	that the corresponding stabilizer cocycle classes are trivial.
	A further difficulty arises when none of the three twisted
	modules is $G$-stable. In this case, contributions from
	nontrivial cocycle classes involve additional scalar factors
	that must be determined. The resulting fusion formulae
	therefore distinguish whether at least one of the three
	modules is $G$-stable.
	
	Throughout the paper, $V$ is assumed to be a simple, rational,
	$C_2$-cofinite and self-dual vertex operator algebra of CFT type,
	and
	\[
	G=\langle a\rangle\times\langle b\rangle
	\cong C_p\times C_p\unlhd\operatorname{Aut}(V).
	\]
	For $g,h\in G$, let $\mathcal M(g)$ denote the set of isomorphism
	classes of irreducible $g$-twisted $V$-modules, and let
	$\mathcal M(g,h)$ denote the subset of $h$-stable modules.
	Let $g_1,g_2,g_3\in G$ satisfy
	\(\langle g_1,g_2\rangle=G\) and \(g_3=g_1g_2\).
	Choose $M^i\in\mathcal M(g_i)$ for $i=1,2,3$, and set
	\[
	\mathcal M(1;g_1,g_2)
	=\mathcal M(1,g_1)\cap\mathcal M(1,g_2).
	\]
	For each $W$ in this set, let $\alpha_W$ be the $2$-cocycle
	associated with its projective $G$-action. Define
	\begin{eqnarray*}
		\mathcal W_+
		&=&
		\{W\in\mathcal M(1;g_1,g_2)\mid[\alpha_W]=1\},\\
		\mathcal W_-
		&=&
		\{W\in\mathcal M(1;g_1,g_2)\mid[\alpha_W]\neq1\}.
	\end{eqnarray*}
	If at least one of $M^1,M^2,M^3$ is $G$-stable,
	Theorem~\ref{thm 5.1} gives
	\[
	N^{M^3}_{M^1,M^2}
	=
	\sum_{W\in\mathcal W_+}
	\frac{S_{M^1,W}S_{M^2,W}\overline{S_{M^3,W}}}
	{S_{V,W}}.
	\]
	If none of the three modules is $G$-stable,
	Theorem~\ref{thm 5.2} gives
	\begin{eqnarray*}
		N^{M^3}_{M^1,M^2}
		=
		\sum_{W\in\mathcal W_+}
		\frac{S_{M^1,W}S_{M^2,W}\overline{S_{M^3,W}}}
		{S_{V,W}}+
		\sum_{W\in\mathcal W_-}
		\kappa_W(g_1,g_2)
		\frac{S_{M^1,W}S_{M^2,W}\overline{S_{M^3,W}}}
		{S_{V,W}},
	\end{eqnarray*}
	where, with the normalizations used in this paper,
	\[
	\kappa_W(g_1,g_2)\in
	\begin{cases}
		\{\sqrt{-1},-\sqrt{-1}\}, & p=2,\\
		\{\xi\in\mathbb C^\times\mid\xi^p=1\}, & p>2.
	\end{cases}
	\]
	When $g_1$ and $g_2$ generate a proper nontrivial subgroup of $G$,
	the problem reduces to the cyclic prime-order case \cite{dl}.
	
	The proof relates fusion coefficients of twisted $V$-modules
	to those of $V^G$-modules through induction. Combining this
	relation with the Verlinde formula for $V^G$ and the orbifold
	$S$-matrix relations gives the desired formula when at least
	one of the three modules is $G$-stable. When none is
	$G$-stable, this method first yields sums of fusion coefficients
	over $G$-orbits. To recover the individual coefficients, we
	use the orbifold $S$-matrix to construct a basis of the
	complex vector space spanned by the isomorphism classes of
	irreducible $g$-twisted modules for each $g\in G$.
	The fusion products of these basis elements yield the
	scalars $\kappa_W(g_1,g_2)$, whose properties lead to the
	second twisted Verlinde formula.
	
	As an application, we consider the rank-one lattice vertex
	operator algebra $V=V_{\mathbb Z\alpha}$ with
	$\langle\alpha,\alpha\rangle=2$ and a Klein four-group $G=\{1,a,b,c\}\cong C_2\times C_2$ of automorphisms of $V$.
	Using the $\Delta$-operator construction \cite{li-twist},
	we describe its irreducible twisted modules and compute the
	corresponding $S$-matrices from theta functions. The extended
	Verlinde algebra \cite{kir-equiv} allows us to identify
	$\kappa_W(g,h)$ with $\alpha_W(g,h)$ for the chosen stabilizing
	operators. We determine all fusion products and show that the
	eight isomorphism classes of irreducible twisted and untwisted
	modules form a group isomorphic to the quaternion group $Q_8$
	under fusion.
	
	This paper is organized as follows. In Section~2, we recall
	twisted modules, modular invariance, fusion rules and the
	Verlinde formula. In Section~3, we study stabilizer
	2-cocycles and the relation between the $S$-matrix of $V^G$
	and the $S$-matrix in the orbifold theory. In Section~4,
	we relate fusion coefficients of twisted $V$-modules to
	those of $V^G$-modules. In Section~5, we prove the two 
	twisted Verlinde formulae. In Section~6, we apply the twisted Verlinde formulae to a rank-one lattice vertex operator algebra example and determine
	its fusion rules.
	
	Throughout this paper, $\mathbb C$, $\mathbb Q$ and $\mathbb Z$
	denote the complex numbers, rational numbers and integers,
	respectively. We write $\mathbb Z_+$ for the positive integers
	and $\mathbb N$ for the nonnegative integers.

	$\mathbf{Acknowledgment}$: J.-C. Sun would like to thank the support of National Natural Science Foundation of China
	(Nos. 12071276, 11931009, and 12226402) and Science and Technology Commission of Shanghai Municipality (No. 25ZR1401126).

	\section{Preliminaries}
	In this section, we assemble the background on vertex operator algebras and orbifold theory needed for the arguments below. We first introduce twisted modules and recall the structural properties of vertex operator algebras. We then examine the modular transformation behavior of trace functions arising from twisted modules and the associated \(S\)-matrices. The section concludes with a review of twisted-module fusion rules and the Verlinde formula, both of which are used in the later discussion.

	\subsection{Twisted Modules}
	
	In this subsection, we recall the notions of twisted modules for vertex operator algebras. We also review several conditions that will be used throughout this paper, including rationality, self-duality, $C_2$-cofiniteness and CFT type condition.
	
	Let $x$ be a formal variable, and let $x_0,x_1,x_2$ be independent
	formal variables. The formal delta function is defined by
	\begin{eqnarray}
		\delta(x)=\sum_{n\in\mathbb{Z}}x^n.\label{7}
	\end{eqnarray}
	
	For a linear space $V$ , we define several linear spaces of series with coefficients
	in $V$:
	\begin{equation}
		V[x]
		=
		\left\{
		\sum_{n\in\mathbb{N}}v_nx^n
		\mid
		v_n\in V,\ \text{all but finitely many }v_n=0
		\right\},\label{1}
	\end{equation}
	
	\begin{equation}
		V[x,x^{-1}]
		=
		\left\{
		\sum_{n\in\mathbb{Z}}v_nx^n
		\mid
		v_n\in V,\ \text{all but finitely many }v_n=0
		\right\},\label{2}
	\end{equation}
	
	\begin{equation}
		V[[x]]
		=
		\left\{
		\sum_{n\in\mathbb{N}}v_nx^n
		\mid
		v_n\in V
		\right\},\label{3}
	\end{equation}
	
	\begin{equation}
		V[[x,x^{-1}]]
		=
		\left\{
		\sum_{n\in\mathbb{Z}}v_nx^n
		\mid
		v_n\in V
		\right\},\label{4}
	\end{equation}
	
	\begin{equation}
		V((x))
		=
		\left\{
		\sum_{n\in\mathbb{Z}}v_nx^n
		\mid
		v_n\in V,\ v_n=0\text{ for sufficiently negative }n
		\right\}.\label{5}
	\end{equation}
	
	The following is the definition of a vertex operator algebra (see \cite{b}, \cite{flm},  \cite{fhl}, \cite{ll}).
	\bd{definition 1} { \em A $\emph{vertex operator algebra}$ is a quadruple $(V,Y,\mathbf{1},\omega)$,
		where
		\[
		V=\bigoplus_{n\in\mathbb{Z}}V_{(n)} \quad \text{for} \,v\in V_{(n)},\quad n=\operatorname{wt}v,
		\]
		is a $\mathbb{Z}$-graded vector space satisfying
		\begin{eqnarray*}
			&&\dim V_{(n)}<\infty\quad \text{for} \, n\in\mathbb{Z},\\
			&&V_{(n)}=0 \quad \text{for sufficiently negative} \, n,
		\end{eqnarray*}
		there exists a $\emph{vacuum vector}$ $\mathbf{1}\in V_{(0)}$ and a linear map
		\begin{eqnarray*}
			&&Y(\cdot,x):V\to
			(\operatorname{End}V)[[x,x^{-1}]]\\
			&&\hspace{1.6cm}v \mapsto Y(v, x) = \sum_{n \in \mathbb{Z}} v_n x^{-n-1},
		\end{eqnarray*}
		called the $\emph{vertex operator map}$. The following conditions
		are assumed for $u,v\in V$: First, the $\emph{truncation condition}$ holds:
		\[
		u_nv=0\quad \text{for sufficiently large } n,
		\]	
		that is,
		\[
		Y(u,x)v\in V((x));
		\]
		next, the following $\emph{vacuum property}$ is satisfied:
		\[
		Y(\mathbf{1},x)=\operatorname{Id}_V,
		\]
		where $\operatorname{Id}_V$ denotes the identity operator on $V$;
		moreover, the $\emph{creation property}$ holds:
		\begin{eqnarray*}
			Y(v,x)\mathbf{1}\in V[[x]]\quad \text{and}\quad
			\lim_{x\rightarrow0}Y(v,x)\mathbf{1}=v;
		\end{eqnarray*}
		and the $\emph{Jacobi identity}$ is given by
		\begin{eqnarray}
			&&x_0^{-1}\delta\left(\frac{x_1-x_2}{x_0}\right)
			Y(u,x_1)Y(v,x_2)-
			x_0^{-1}\delta\left(\frac{x_2-x_1}{-x_0}\right)
			Y(v,x_2)Y(u,x_1)\notag\\
			&&\hspace{0.5cm}=
			x_2^{-1}\delta\left(\frac{x_1-x_0}{x_2}\right)
			Y(Y(u,x_0)v,x_2).\label{6}
		\end{eqnarray}
		There exists a distinguished homogeneous vector
		$\omega\in V_{(2)}$, called the $\emph{conformal vector}$, such that
		\[
		Y(\omega,x)=\sum_{n\in\mathbb{Z}}L(n)x^{-n-2}.
		\]
		The operators $L(n)$ satisfy the $\emph{Virasoro algebra relations}$
		\[
		[L(m),L(n)]
		=(m-n)L(m+n)
		+\frac{1}{12}(m^{3}-m)\delta_{m+n,0}c_V
		\]
		for all $m,n\in\mathbb{Z}$, where $c_V\in\mathbb{C}$ is called the
		$\emph{central charge}$ of $V$.
		Moreover, we also have:
		\[
		L(0)v=nv=(\operatorname{wt}v)v
		\quad \text{for}\,v\in V_{(n)}, n\in\mathbb{Z},
		\]
		and finally, the $L(-1)$-$\emph{derivative property}$ holds:
		\[
		Y(L(-1)v,x)=\frac{d}{dx}Y(v,x)
		\quad \text{for}\,v\in V.
		\]
	} \ed
	
	We now recall the definition of an automorphism of a vertex operator algebra (cf. \cite{flm}, \cite{fhl}, \cite{ll}).
	\bd{definition 2}{\em
		Let $(V,Y,\mathbf{1},\omega)$ be a vertex operator algebra. An
		$\emph{automorphism}$ of $V$ is a linear bijective map
		\[
		g:V\rightarrow V
		\]
		such that
		\[
		g(Y(u,x)v)=Y(g(u),x)g(v) \quad \text{for}\,u,v\in V
		\]
		and
		\[
		g(\mathbf{1})=\mathbf{1},\quad g(\omega)=\omega .
		\]
		Denote by Aut($V$) the group of all automorphisms of $V$.
	}\ed
	
	Let $g$ be an automorphism of $V$ of finite order $T$.
	The eigenspace decomposition of $V$ with respect to the action of $g$ is
	given by
	\begin{eqnarray*}
		V=\bigoplus_{r\in\mathbb{Z}/T\mathbb{Z}}V^r,
	\end{eqnarray*}
	where $V^r=\{v\in V\mid g v=e^{\frac{-2\pi \sqrt{-1}r}{T}} v\}.$ We use $r$ to denote both an integer in the range $0\leq r\leq T-1$ and its residue class modulo $T$.
	
	The following definitions are taken from \cite{dlm}.
	\bd{definition 3}{\em
		A $\emph{weak g-twisted V-module}$ $M$ is a vector space equipped with a
		linear map
		\begin{eqnarray*}
			&&Y_M(\cdot,x):V\to (\operatorname{End}M)[[x^{\frac{1}{T}},x^{-\frac{1}{T}}]]\\
			&&\hspace{1.8cm}v \mapsto Y_M(v, x) = \sum_{n \in \frac{1}{T}\mathbb{Z}} v_n x^{-n-1}\quad(v_n\in\operatorname{End}M),
		\end{eqnarray*}
		which satisfies the following: for all $0\leq r\leq T-1$, $u\in V^r$, $v\in V$ and $w\in M$,
		\begin{eqnarray}
			&&Y_M(u,x)=\sum_{n\in\frac{r}{T}+\mathbb{Z}}u_nx^{-n-1},\label{10a}\\
			&&u_lw=0\quad \text{for}\, l\gg0,\label{8a}\\
			&&Y_M(\mathbf{1},x)=\operatorname{Id}_M,\label{9a}\\
			&&x_0^{-1}\delta\left(\frac{x_1-x_2}{x_0}\right)
			Y_M(u,x_1)Y_M(v,x_2)-x_0^{-1}\delta\left(\frac{x_2-x_1}{-x_0}\right)
			Y_M(v,x_2)Y_M(u,x_1)\notag\\
			&&\hspace{0.5cm}=
			x_2^{-1}
			\left(\frac{x_1-x_0}{x_2}\right)^{-\frac{r}{T}}
			\delta\left(\frac{x_1-x_0}{x_2}\right)
			Y_M(Y(u,x_0)v,x_2).\label{8}
		\end{eqnarray}	
	}\ed

	\bd{definition 5}{\em
		An $\emph{admissible g-twisted V-module}$ is a weak $g$-twisted $V$-module
		$M$ with a $\frac{1}{T}\mathbb{N}$-grading
		\begin{eqnarray}
			M=\bigoplus_{n\in\frac{1}{T}\mathbb{N}}M(n),\label{10}
		\end{eqnarray}
		which satisfies
		\begin{eqnarray}
			v_m M(n)\subseteq M(n+\operatorname{wt}v-m-1)\label{11}
		\end{eqnarray}
		for homogeneous $v\in V$.
	}\ed

	\bd{definition 4}{\em
		An $\emph{(ordinary) g-twisted V-module}$ is a weak $g$-twisted $V$-module $M$ which
		carries a $\mathbb{C}$-grading induced by the spectrum of $L(0)$, where $L(0)$ is the
		component operator of $Y_M(\omega,x)=\sum_{n\in\mathbb{Z}}L(n)x^{-n-2}.$
		Specifically, we have
		\begin{eqnarray*}
			M=\bigoplus_{\lambda\in\mathbb{C}}M_\lambda,
		\end{eqnarray*}
		where $M_\lambda=\{w\in M\mid L(0)w=\lambda w\}.$
		Moreover, it is required that $\dim M_\lambda<\infty$ for all $\lambda$,
		and for any fixed $\lambda_0$, $M_{\frac{n}{T}+\lambda_0}=0$
		for all sufficiently small integers $n$.
	}\ed

	\br{r1}{\em  Following \cite{dlm3}, we interchange the definitions of $g$-twisted modules
		and $g^{-1}$-twisted modules.
	}\er

	\br{r7}{\em  If $g=1$, these notions reduce to the usual notions of weak,
		admissible and ordinary $V$-modules (cf. \cite{dlm1}).
	}\er
	
	The following definition is due to \cite{dlm}.
	\bd{definition 6}{\em
		Let $g$ be an automorphism of a vertex operator algebra $V$ of finite
		order. We say that $V$ is $\emph{g-rational}$ if the admissible $g$-twisted
		module category is semisimple.
		In particular, a vertex operator algebra $V$ is called $\emph{rational}$ if it is
		$1$-rational.
	}\ed
	
	The following results are well known (see \cite{dlm}).
	
	\bt{thm 8}
	Suppose that $V$ is a $g$-rational vertex operator algebra. Then the following statements hold:

	\begin{enumerate}[
		label=\textup{(\arabic*)},
		leftmargin=*,
		itemsep=0pt,
		topsep=0pt,
		parsep=0pt
		]
		\item Every irreducible admissible $g$-twisted $V$-module is an ordinary
		$g$-twisted $V$-module. Moreover, for any irreducible admissible
		$g$-twisted $V$-module $M$, there exists $\lambda\in\mathbb C$ such that
		\begin{eqnarray*}
			M=\bigoplus_{n\in\frac{1}{T}\mathbb N}M_{\lambda+n},
		\end{eqnarray*}
		where $M_{\lambda}\neq0$. The number $\lambda$ is called the conformal
		weight of $M$.
		
		\item There are only finitely many irreducible admissible
		$g$-twisted $V$-modules up to isomorphism.
	\end{enumerate}
	\et

	We next recall the restricted dual. Let $M=\bigoplus_{n\in\frac{1}{T}\mathbb{N}}M(n)$
	be an admissible $g$-twisted $V$-module. Define the $\emph{restricted dual}$ of $M$ as follows:
	\begin{eqnarray*}
		M'=\bigoplus_{n\in\frac{1}{T}\mathbb{N}}M(n)^*,
	\end{eqnarray*}
	where $M(n)^*=\operatorname{Hom}_{\mathbb{C}}(M(n),\mathbb{C})$.
	For $v\in V$, define a vertex operator $Y_{M'}(v,z)$ on $M'$ by
	\begin{eqnarray*}
		\langle Y_{M'}(v,z)f,u\rangle
		=
		\langle f,
		Y_M(e^{zL(1)}(-z^{-2})^{L(0)}v,z^{-1})u
		\rangle ,
	\end{eqnarray*}
	where $\langle f,w\rangle=f(w)$
	denotes the natural pairing between $M'$ and $M$.  It is known from \cite{fhl}, \cite{xxp} and \cite{xf} that
	$(M',Y_{M'})$ naturally carries the structure of an admissible
	$g^{-1}$-twisted $V$-module. More generally, if instead $M=\bigoplus_{\lambda\in\mathbb{C}}M_\lambda$
	is a $g$-twisted $V$-module, we can also define the restricted dual of $M$ in the same way. In this case, $M'$ becomes a $g^{-1}$-twisted $V$-module. Furthermore, $M$ is irreducible if and only if $M'$ is irreducible.
	
	In particular, if $(M,Y_M)$ is a $V$-module, its restricted dual $(M',Y_{M'})$ is also a $V$-module. We call a $V$-module $M$ $self$-$dual$ if there exists a $V$-module isomorphism between $M$ and
	$M'$. Similarly, a vertex operator algebra $V$ is called $self$-$dual$ if
	$V$ and its restricted dual $V'$ are isomorphic as $V$-modules.
	
	We next recall the finiteness condition known as $C_2$-cofiniteness (cf. \cite{z}).
	\bd{definition 9}{\em
		A vertex operator algebra $V$ is said to be $C_2$-$\emph{cofinite}$ if
		\begin{eqnarray*}
			\dim V/C_2(V)<\infty,
		\end{eqnarray*}
		where $C_2(V)=\operatorname{span}\{u_{-2}v\mid u,v\in V\}$.
	}\ed
	
	\bd{definition 10}{\em
		A vertex operator algebra $V$ is said to be of $\emph{CFT type}$ if $V=\bigoplus_{n\geq0}V_{(n)}$ and $V_{(0)}=\mathbb{C}\mathbf{1}.$
	}\ed
	
	Let $V$ be a vertex operator algebra. For any subgroup $G$ of $\operatorname{Aut}(V)$, the
	set of $G$-fixed points
	\begin{eqnarray*}
		V^G=\{v\in V\mid g(v)=v\ \text{for all }g\in G\}
	\end{eqnarray*}
	forms a vertex operator subalgebra. The following result about fixed-point vertex operator algebras was
	proved in \cite{cm} and \cite{m}.
	
	\bt{thm 11}
	Let $V$ be a simple, rational, $C_2$-cofinite and self-dual vertex
	operator algebra of CFT type. Then for any solvable subgroup
	$G\leq\operatorname{Aut}(V)$, the fixed-point subalgebra
	$V^G$ is also a simple, rational, $C_2$-cofinite and self-dual vertex
	operator algebra of CFT type.
	\et
	
	The following result follows from Lemma 4.2 of
	\cite{adjr}.
	
	\bp{pp 12}
	Suppose that $V$ is a simple, rational, $C_2$-cofinite and self-dual
	vertex operator algebra of CFT type. Then $V$ is $g$-rational for any
	finite-order automorphism $g$ of $V$.
	\ep
	
	\subsection{Modular Invariance}
	
	In this subsection, we collect the results on modular invariance  from \cite{z} and \cite{dlm3}.
	Throughout this subsection, we assume that $V$ is a simple, rational, $C_2$-cofinite
	and self-dual vertex operator algebra of CFT type, and let $G$ be a
	finite subgroup of $\operatorname{Aut}(V)$.
	Let $g\in G$ be an automorphism of finite order $T$ and $M$ be an
	irreducible $g$-twisted $V$-module. By Theorem \ref{thm 8}, $M$ admits the decomposition
	\begin{eqnarray*}
		M=\bigoplus_{n\in\frac{1}{T}\mathbb{N}}M_{\lambda+n}.
	\end{eqnarray*}
	By Proposition~\ref{pp 12}, $V$ is $g$-rational for $g\in G$.
	
	The automorphism subgroup $G$ naturally acts on the category of weak twisted $V$-modules (cf. \cite{dlm3}). More precisely, let $g,h\in G$ and suppose that
	$(M,Y_M)$ is a weak $g$-twisted $V$-module.
	The vector space $M$ carries a weak
	$h^{-1}gh$-twisted $V$-module structure $(M\circ h,Y_{M\circ h})$, defined by
	\begin{eqnarray*}
		Y_{M\circ h}(v,x)=Y_M(hv,x)\quad \text{for}\,v\in V,
	\end{eqnarray*}
	where $M\circ h \cong M$ as vector space.
	This gives a right action of $G$
	on the set of weak twisted $V$-modules, as well as on their
	isomorphism classes. We use the notation
	\begin{eqnarray*}
		(M,Y_M)\circ h=(M\circ h,Y_{M\circ h})=M\circ h .
	\end{eqnarray*}
	In particular, $h$  acts on the set of
	$g$-twisted $V$-modules if $g$, $h$ commute.
	
	A $g$-twisted $V$-module $M$ is called $\emph{h-stable}$ if $M\circ h\cong M$
	as $g$-twisted $V$-modules. Let $\mathcal{M}(g)$ denote the set of
	isomorphism classes of irreducible $g$-twisted $V$-modules, and define
	\begin{eqnarray*}
		\mathcal{M}(g,h)
		=
		\{M\in\mathcal{M}(g)\mid M\circ h\cong M\}.
	\end{eqnarray*}
	Since $V$ is $g$-rational, Theorem \ref{thm 8} implies that both
	$\mathcal{M}(g)$ and $\mathcal{M}(g,h)$ are finite sets.

	For an irreducible $g$-twisted $V$-module $M$, define $G_M=\{h\in G\mid M\circ h\cong M\}$,
	which is a subgroup of $G$. By Schur's Lemma, there exists a
	projective representation $\varphi$ of $G_M$ on $M$ such that
	\begin{eqnarray}
		\varphi(h)Y_M(u,x)\varphi(h)^{-1}=Y_M(hu,x) \quad \text{for}\, h\in G_M.\label{13}
	\end{eqnarray}
	If $h=1$, we choose $\varphi(1)=1$. More precisely, Schur's lemma implies that there are scalars
	$\alpha_M(h,k)\in\mathbb C^\times$ such that
	\begin{eqnarray}
	\varphi_M(h)\varphi_M(k)
	=\alpha_M(h,k)\varphi_M(hk)
	\quad \text{for}\, h,k\in G_M.\label{2.15}
\end{eqnarray}
	Associativity makes $\alpha_M$ a normalized $2$-cocycle. Moreover, the element $g$ lies in the
	subgroup $G_M$. In fact, for an admissible $g$-twisted $V$-module $M$,
	the automorphism $g$ acts on each homogeneous subspace $M(n)$ by
	\begin{eqnarray*}
		g|_{M(n)}=e^{2\pi \sqrt{-1} n},
	\end{eqnarray*}
	where $n\in\frac{1}{T}\mathbb{Z}$ (cf. \cite{dxy}). In particular, any admissible $g$-twisted module is $g$-stable.
	
	Set $o(v)=v_{\operatorname{wt}v-1}$ for homogeneous $v\in V$. Let $\mathbb{H}$ denote the complex upper half-plane. We set $q=e^{2\pi\sqrt{-1}\tau}$,
	where $\tau\in\mathbb{H}$. Let $P(G)$ denote the set of ordered commuting pairs
	in $G$. For $(g,h)\in P(G)$ and an irreducible
	$g$-twisted $V$-module $M\in\mathcal{M}(g,h)$, define the trace function by
	\begin{eqnarray}
		Z_M(v,(g,h),\tau)
		=
		\operatorname{tr}_{M}
		o(v)\varphi(h)q^{L(0)-\frac{c}{24}}
		=
		q^{\lambda-\frac{c}{24}}
		\sum_{n\in\frac{1}{T}\mathbb{N}}
		\operatorname{tr}_{M_{\lambda+n}}
		o(v)\varphi(h)q^n,\label{12}
	\end{eqnarray}
	where $v$ is a homogeneous element of $V$. The trace function $Z_M(v,(g,h),\tau)$ is holomorphic on $\mathbb{H}$ (see
	\cite{z}, \cite{dlm3}). For simplicity, we write $Z_M(v,\tau)=Z_M(v,(g,1),\tau)$.

	There is another vertex operator algebra $(V,Y[\, \cdot,\,x \,],\mathbf{1},
	\widetilde{\omega})$ associated to $V$ in \cite{z}. Here $\widetilde{\omega}=\omega-\frac{c}{24}\mathbf{1}$ and
	\begin{eqnarray*}
		Y[v,x]
		=
		Y(v,e^x-1)e^{x\cdot\operatorname{wt}v}
		=
		\sum_{n\in\mathbb{Z}}v[n]x^{-n-1}
	\end{eqnarray*}
	for homogeneous $v\in V$. We also write
	\begin{eqnarray*}
		Y[\widetilde{\omega},x]
		=
		\sum_{n\in\mathbb{Z}}L[n]x^{-n-2}.
	\end{eqnarray*}
	If $v\in V$ is homogeneous with respect to $L[0]$, we denote its
	weight by $\operatorname{wt}[v]$.

	For
	$(g,h)\in P(G)$ and $M\in\mathcal{M}(g,h)$, the trace function
	$Z_M(v,(g,h),\tau)$ is a function on $V\times\mathbb{H}$. Let $W$ be
	the vector space spanned by all such functions, namely,
	\begin{eqnarray*}
		W=\operatorname{span}
		\{Z_M(v,(g,h),\tau)\mid (g,h)\in P(G),\ M\in\mathcal{M}(g,h)\}.
	\end{eqnarray*}
	It follows from \cite{dlm3} that $\dim W=
	\sum_{(g,h)\in P(G)}
	|\mathcal{M}(g,h)|.$

	The modular group $\Gamma=SL(2,\mathbb Z)$ is the group of
	$2\times2$ integral matrices with determinant $1$. We next introduce the action of the modular group $\Gamma=SL(2,\mathbb Z)$ on $W$, such that
	\begin{eqnarray*}
		Z_M|_\gamma(v,(g,h),\tau)
		=
		(c\tau+d)^{-\operatorname{wt}[v]}
		Z_M(v,(g,h),\gamma\tau),
	\end{eqnarray*}
	where
	\begin{eqnarray*}
		\gamma:\tau\mapsto\frac{a\tau+b}{c\tau+d},
		\quad
		\gamma=
		\begin{pmatrix}
			a&b\\
			c&d
		\end{pmatrix}
		\in \Gamma=SL(2,\mathbb Z).
	\end{eqnarray*}
	Moreover, the modular group acts on the right of $P(G)$ by
	\begin{eqnarray*}
		(g,h)\gamma=(g^ah^c,g^bh^d)\quad \text{for}\,\gamma=
		\begin{pmatrix}
			a&b\\
			c&d
		\end{pmatrix}\in \Gamma.
	\end{eqnarray*}
	
	We recall the following result, which was established in \cite{z} and \cite{dlm3}.
	
	\bt{thm 13}
	Let $V$ be a simple, rational, $C_2$-cofinite
	and self-dual vertex operator algebra of CFT type and $G$ a
	finite subgroup of $\operatorname{Aut}(V)$. We assume that $$W=\operatorname{span}
	\{Z_M(v,(g,h),\tau)\mid (g,h)\in P(G),\ M\in\mathcal{M}(g,h)\}.$$ Then there
	exists a representation
	\begin{eqnarray*}
		\rho:\Gamma\longrightarrow GL(W)
	\end{eqnarray*}
	such that for $(g,h)\in P(G)$,
	$\gamma=
	\begin{pmatrix}
		a&b\\
		c&d
	\end{pmatrix}
	\in\Gamma,$
	and  $M\in\mathcal{M}(g,h)$, we have
	\begin{eqnarray*}
		Z_M|_{\gamma}(v,(g,h),\tau)
		=
		\sum_{N\in\mathcal{M}(g^ah^c,g^bh^d)}
		\gamma_{M,N}
		Z_N(v,(g,h)\gamma,\tau),
	\end{eqnarray*}
	where $\rho(\gamma)=(\gamma_{M,N}).$
	That is,
	\begin{eqnarray*}
		Z_M(v,(g,h),\gamma\tau)
		=
		(c\tau+d)^{\operatorname{wt}[v]}
		\sum_{N\in\mathcal{M}(g^ah^c,g^bh^d)}
		\gamma_{M,N}
		Z_N(v,(g,h)\gamma,\tau).
	\end{eqnarray*}
	\et

	Since the modular group $\Gamma=SL(2,\mathbb Z)$ is generated by the two
	elements
	\begin{eqnarray*}
		S=
		\begin{pmatrix}
			0&-1\\
			1&0
		\end{pmatrix}
		\,\text{and}\,\,
		T=
		\begin{pmatrix}
			1&1\\
			0&1
		\end{pmatrix},
	\end{eqnarray*}
	the representation $\rho$ of $\Gamma$ on the space $W$ is
	completely determined by the matrices $\rho(S)$ and $\rho(T)$. The
	matrix $\rho(S)$ is called the $S$-$matrix$ of the orbifold theory.
	There are two special cases of the $S$-transformation:
	\begin{eqnarray*}
		Z_M\left(v,-\frac{1}{\tau}\right)
		=
		\tau^{\operatorname{wt}[v]}
		\sum_{N\in\mathcal{M}(1,g^{-1})}
		S_{M,N}Z_N(v,(1,g^{-1}),\tau)
	\end{eqnarray*}
	for $M\in\mathcal{M}(g)=\mathcal{M}(g,1)$ and
	\begin{eqnarray*}
		Z_N\left(v,(1,g),-\frac{1}{\tau}\right)
		=
		\tau^{\operatorname{wt}[v]}
		\sum_{M\in\mathcal{M}(g)}
		S_{N,M}Z_M(v,\tau)
	\end{eqnarray*}
	for $N\in\mathcal{M}(1,g)$. Here the matrix $S=(S_{M,N})_{M,N\in\mathcal{M}(1)}$ is called the $S$-$matrix$ of $V$ and is independent of the choice of vector $v$.
	
	\subsection{Fusion Rules for Twisted Modules and Verlinde Formula}
	In this subsection, we recall several results on the fusion rules of
	twisted modules from \cite{dlxy}. We also recall the Verlinde formula, as established in \cite{h1} and \cite{dln}. Throughout this subsection, we assume
	that $V$ is a simple, rational, $C_2$-cofinite, self-dual vertex
	operator algebra of CFT type, and that $G$ is a finite abelian subgroup
	of $\operatorname{Aut}(V)$. It follows from Theorem \ref{thm 11} that
	the fixed-point subalgebra $V^G$ is also
	simple, rational, $C_2$-cofinite, self-dual vertex
	operator algebra of CFT type.

	We first recall some basic notions about modular tensor categories
	from \cite{bk}, \cite{ko} and \cite{egno}.
	\bd{definition 2.15}{\em Let $\mathcal{C}$ be a $\emph{modular tensor category}$ with
		tensor product functor $\otimes$, unit object $\mathbf{1}_{\mathcal C}$,
		unit isomorphisms $l$ and $r$, associativity isomorphism $a$, and
		braiding isomorphism $c$. An $\emph{algebra}$ in $\mathcal{C}$ consists of an object $A\in\mathcal C$
		together with morphisms
		\begin{eqnarray*}
			\mu:A\otimes A\to A,
			\quad
			\iota_A:\mathbf{1}_{\mathcal C}\hookrightarrow A,
		\end{eqnarray*}
		which satisfy the following associativity and unit conditions:
		\begin{enumerate}[
			label=\textup{(\arabic*)},
			leftmargin=*,
			itemsep=0pt,
			topsep=0pt,
			parsep=0pt
			]
			\item \textit{Associativity.}
			The compositions
			\begin{eqnarray*}
				\mu\circ(\mu\otimes \operatorname{Id}_A)\circ a,
				\quad
				\mu\circ(\operatorname{Id}_A\otimes\mu):
				A\otimes(A\otimes A)\to A
			\end{eqnarray*}
			are equal.
			
			\item \textit{Unit.}
			The composition
			\begin{eqnarray*}
				\mu\circ(\iota_A\otimes\operatorname{Id}_A):
				A=\mathbf{1}_{\mathcal C}\otimes A\to A
			\end{eqnarray*}
			is equal to $l_A$; and the composition
			\begin{eqnarray*}
				\mu\circ(\operatorname{Id}_A\otimes\iota_A):
				A=A\otimes\mathbf{1}_{\mathcal C}\to A
			\end{eqnarray*}
			is equal to $r_A$.
		\end{enumerate}
	}\ed

	We denote the algebra object $(A,\mu,\iota_A)$ simply by
	$A$. The algebra
	object $A$ is called $\emph{commutative}$ if
	\begin{eqnarray*}
		\mu\circ c_{A,A}=\mu,
	\end{eqnarray*}
	where $c_{A,A}:A\otimes A\rightarrow A\otimes A$ is the braiding
	isomorphism.
	
	\bd{definition 2.16}{\em
		Let $A$ be an algebra object in $\mathcal{C}$. The category
		$\operatorname{Rep}(A)$  is defined as follows. An object
		of $\operatorname{Rep}(A)$ is a pair $(M,\mu_M)$, where
		$M\in\mathcal{C}$ and
		\begin{eqnarray*}
			\mu_M:A\otimes M\to M
		\end{eqnarray*}
		is a morphism in $\mathcal{C}$ satisfying the following conditions:
		\begin{eqnarray*}
			&&\mu_M\circ(\mu\otimes\operatorname{Id}_M)\circ a
			=
			\mu_M\circ(\operatorname{Id}_A\otimes\mu_M):
			A\otimes(A\otimes M)\to M,\\
			&&\mu_M\circ(\iota_A\otimes\operatorname{Id}_M)
			=
			l_M:
			\mathbf{1}_{\mathcal C}\otimes M\to M .
		\end{eqnarray*}
		For two objects $(M_1,\mu_{M_1})$ and $(M_2,\mu_{M_2})$ in
		$\operatorname{Rep}(A)$, the morphisms are given by
		\begin{eqnarray*}
			\operatorname{Hom}_{\operatorname{Rep}(A)}
			((M_1,\mu_{M_1}),(M_2,\mu_{M_2}))
			=
			\{\varphi\in\operatorname{Hom}_{\mathcal C}(M_1,M_2)
			\mid
			\mu_{M_2}\circ(\operatorname{Id}_A\otimes\varphi)
			=
			\varphi\circ\mu_{M_1}\}.
		\end{eqnarray*}
	}\ed
	
	The following result was proved in \cite{ko}.
	
	\bt{thm 17}
	The category $\operatorname{Rep}(A)$ is a tensor category with unit object
	$A$.
	\et
	
	We also need the following results from Theorem~1.6 of \cite{ko}.
	
	\bt{thm 18}
	Define a functor $\mathcal{F}:\mathcal{C}\to\operatorname{Rep}(A)$
	by
	\begin{eqnarray*}
		\mathcal{F}(M)=A\otimes M,
		\quad
		\mu_{\mathcal{F}(M)}=\mu\otimes\operatorname{Id}_M \quad \text{for} \,\, M\in \mathcal{C}.
	\end{eqnarray*}
	Then the following statements hold:
	
	\begin{enumerate}[
		label=\textup{(\arabic*)},
		leftmargin=*,
		itemsep=0pt,
		topsep=0pt,
		parsep=0pt
		]
		\item The functor $\mathcal{F}$ is exact.
		
		\item The functor $\mathcal{F}$ is a tensor functor.
		
		\item Let $G:\operatorname{Rep}(A)\to\mathcal{C}$
		be the forgetful functor defined by $G(M,\mu_M)=M.$
		Then, for every $M \in \mathcal{C}$ and $X\in\operatorname{Rep}(A)$, there exists a natural
		isomorphism
		\begin{eqnarray*}
			\operatorname{Hom}_{\operatorname{Rep}(A)}
			(\mathcal{F}(M),X)
			\cong
			\operatorname{Hom}_{\mathcal C}(M,G(X)).
		\end{eqnarray*}
	\end{enumerate}
	\et

	Let $\mathcal{C}_V$ denote the category of ordinary $V$-modules and
	$\mathcal{C}_{V^G}$ the category of ordinary $V^G$-modules. It follows
	from \cite{h2} that both $\mathcal{C}_V$ and $\mathcal{C}_{V^G}$ are
	modular tensor categories.
	Moreover, by \cite{ko}, \cite{hkl} and \cite{ckm}, the vertex operator algebra $V$ can be
	regarded as a commutative associative algebra object in
	$\mathcal{C}_{V^G}$. More precisely, we have the decomposition $V=\bigoplus_{\chi\in\operatorname{Irr}(G)}V^\chi,$
	where $\operatorname{Irr}(G)$ denotes the set of irreducible characters
	of $G$ and each $V^\chi$ is an irreducible $V^G$-module (cf.
	\cite{djx}). Hence, $V$ is a direct sum of simple objects in the modular
	tensor category $\mathcal{C}_{V^G}$.
	
	Viewing $V$ as an algebra object in $\mathcal{C}_{V^G}$, we define
	the category $\operatorname{Rep}(V)$ as in Definition~\ref{definition 2.16}. By \cite{ko} (see also \cite{ckm}), there
	exists a categorical tensor product functor
	\begin{eqnarray*}
		\boxtimes_V:\operatorname{Rep}(V)\times\operatorname{Rep}(V)
		\to\operatorname{Rep}(V),
	\end{eqnarray*}
	which is associative. We denote the tensor product of two objects
	$M,N\in\operatorname{Rep}(V)$ by $M\boxtimes_V N.$
	Furthermore, $\operatorname{Rep}(V)$ is a fusion category. In
	particular, it is a semisimple category with finitely many
	inequivalent simple objects.
	
	Before defining the fusion rules among twisted modules, we first recall
	the notion of intertwining operators (cf. \cite{xxp}).
	Let $g_1,g_2,g_3$ be mutually commuting automorphisms of $V$ with
	finite orders $T_1,T_2,T_3$, respectively. The vector space $V$ has a decomposition into common eigenspaces for the actions of $g_1$ and $g_2$:
	\begin{eqnarray*}
		V=\bigoplus_{\substack{0\leq j_1\leq T_1-1,\\0\leq j_2\leq T_2-1}}
		V^{(j_1,j_2)},
	\end{eqnarray*}
	where $V^{(j_1,j_2)}
	=
	\{v\in V\mid g_s(v)=e^{\frac{-2\pi \sqrt{-1}j_s}{T_s}}v,\ s=1,2\},0\leq j_1\leq T_1-1,0\leq j_2\leq T_2-1.$
	
	The following definition is due to \cite{xxp}.
	\bd{definition 19}{\em
		Let $(M_i,Y_{M_i})$ be a weak $g_i$-twisted $V$-module for
		$i=1,2,3$. An $\emph{intertwining operator of type}$
		$\binom{M_3}{M_1\,M_2}$ is a linear map
		\begin{eqnarray*}
			&&\mathcal{Y}(\cdot,x):M_1
			\to
			\operatorname{Hom}(M_2,M_3)\{x\},\\
			&&\hspace{1.6cm}w \mapsto \mathcal{Y}(w,x)
			=
			\sum_{n\in\mathbb C}w_nx^{-n-1},
		\end{eqnarray*}
		which satisfies the following conditions:
		\begin{enumerate}[label=\textup{(\arabic*)}, leftmargin=*]
			
			\item \textit{Lower truncation.}
			For  $w^1\in M_1$, $w^2\in M_2$ and any fixed $c\in\mathbb C$,
			\begin{eqnarray*}
				w^1_{c+n}w^2=0\quad \text{for}\,n\in\mathbb {Q}\,\,\text{sufficiently large};
			\end{eqnarray*}
			
			\item \textit{The Jacobi identity.}
			For any $u\in V^{(j_1,j_2)}$ with $j_1,j_2\in \mathbb{Z}$ and $w^1\in M_1$, the following identity
			holds:
			\begin{eqnarray}
				&&x_0^{-1}\left(\frac{x_1-x_2}{x_0}\right)^{\frac{j_1}{T_1}}
				\delta\left(\frac{x_1-x_2}{x_0}\right)
				Y_{M_3}(u,x_1)\mathcal{Y}(w^1,x_2)\notag
				\\
				&&-
				x_0^{-1}\left(\frac{x_2-x_1}{-x_0}\right)^{\frac{j_1}{T_1}}
				\delta\left(\frac{x_2-x_1}{-x_0}\right)
				\mathcal{Y}(w^1,x_2)Y_{M_2}(u,x_1)\notag
				\\
				&&\hspace{-0.3cm}=
				x_2^{-1}
				\left(\frac{x_1-x_0}{x_2}\right)^{-\frac{j_2}{T_2}}
				\delta\left(\frac{x_1-x_0}{x_2}\right)
				\mathcal{Y}(Y_{M_1}(u,x_0)w^1,x_2);\label{15}
			\end{eqnarray}
			\item \textit{The $L(-1)$-derivative property.}
			For any $w^1\in M_1$,
			\begin{eqnarray}
				\frac{d}{dx}\mathcal{Y}(w^1,x)
				=
				\mathcal{Y}(L(-1)w^1,x).\label{16}
			\end{eqnarray}
			
		\end{enumerate}
		The vector space of all intertwining operators of type
		$\binom{M_3}{M_1\,M_2}$ is denoted by
		\begin{eqnarray*}
			I_V\binom{M_3}{M_1\,M_2}.
		\end{eqnarray*}
	}\ed

	\bd{definition 20}{\em  Let $(M_i,Y_{M_i})$ be a weak $g_i$-twisted $V$-module for
		$i=1,2,3$. The $\emph{fusion rule}$ is given by
		\begin{eqnarray*}
			N_{M_1M_2}^{M_3}
			=
			\dim I_V
			\binom{M_3}{M_1\,M_2}.
		\end{eqnarray*}
	}\ed

	The following result follows from Proposition 3.46 of \cite{ckm} (see also Definition 3.1 of \cite{dlxy}).
	\bp{pp 20}
	$\operatorname{Rep}(V)$ is the subcategory of $\mathcal{C}_{V^G}$
	consisting of every $V^G$-module $W$ together with a
	$V^G$-intertwining operator
	\begin{eqnarray*}
		Y_W(\cdot,x):
		V\to(\operatorname{End}W)\{x\}
	\end{eqnarray*}
	of type $\binom{W}{V\,W}$,
	such that the following conditions are satisfied:

	\begin{enumerate}[
		label=\textup{(\arabic*)},
		leftmargin=*,
		itemsep=0pt,
		topsep=0pt,
		parsep=0pt
		]
		
		\item \textit{Associativity.} For any $u,v\in V$, $w\in W$ and $w'\in W'$, the formal series
		\begin{eqnarray*}
			\langle w',
			Y_W(u,x_1)Y_W(v,x_2)w\rangle
		\end{eqnarray*}
		and
		\begin{eqnarray*}
			\langle w',
			Y_W(Y(u,x_1-x_2)v,x_2)w\rangle
		\end{eqnarray*}
		converge on the domains $|x_1|>|x_2|>0$ and $|x_2|>|x_1-x_2|>0,$
		respectively, to multivalued analytic functions which coincide on their
		common domain.
		
		\item \textit{Unit.} $Y_W(\mathbf{1},x)=\operatorname{Id}_W.$
	\end{enumerate}
	\ep
	
	We remark that the category $\operatorname{Rep}(V)$ contains objects
	more general than ordinary $V$-modules. The following result
	can be found in \cite{k1}, \cite{k2} and \cite{dlxy}.

	\bp{pp 21} Let $V$ be a simple, rational, $C_2$-cofinite, self-dual vertex
	operator algebra of CFT type, and let $G$ be a finite abelian subgroup
	of $\operatorname{Aut}(V)$. Then the following statements hold:
	\begin{enumerate}[label=\textup{(\arabic*)}, leftmargin=*,
		itemsep=0pt, topsep=0pt]
		
		\item If $W$ is a $g$-twisted $V$-module for some $g\in G$, then $W$ is
		an object of $\operatorname{Rep}(V)$. Moreover, if $W_i$ is a
		$g_i$-twisted $V$-module with $g_i\in G$ for $i=1,2$, then $W_1$ and
		$W_2$ are equivalent as objects in $\operatorname{Rep}(V)$ if and only
		if $g_1=g_2$ and $W_1\cong W_2$ as twisted $V$-modules.
		
		\item If $W$ is a simple object in $\operatorname{Rep}(V)$, then $W$ is
		an irreducible $g$-twisted $V$-module for some $g\in G$.
	\end{enumerate}
	\ep
	
	As a result, the category $\operatorname{Rep}(V)$ decomposes as $\operatorname{Rep}(V)
	=
	\bigoplus_{g\in G}\mathcal{C}_{V,g},$
	where $\mathcal{C}_{V,g}$ denotes the category of $g$-twisted
	$V$-modules (cf. \cite{dxy2}).
	
	We now recall another notion of fusion rules for twisted modules. Suppose that $M^i$ is a $g_i$-twisted $V$-module with
	$g_i\in G$ for $i=1,2,3$. By Proposition~\ref{pp 21}, the modules $M^1$,
	$M^2$ and $M^3$ can be regarded as objects in $\operatorname{Rep}(V)$.
	Therefore, their tensor product
	\begin{eqnarray*}
		M^1\boxtimes_V M^2
	\end{eqnarray*}
	exists in $\operatorname{Rep}(V)$. As $\operatorname{Rep}(V)$ is a fusion category, it is
	semisimple and the decomposition of $M^1\boxtimes_V M^2$ into simple
	objects is unique. We define fusion rules $N_{M^1,M^2}^{M^3}$ to be the
	multiplicity of the simple object $M^3$ in $M^1\boxtimes_V M^2$. By \cite{dlxy}, this definition of fusion rules is equivalent to the one
	given in Definition~\ref{definition 20}.
	
	\br{remark 23}{\em If there exist weak $g_s$-twisted modules $(M_s,Y_{M_s})$ for
		$s=1,2,3$ such that $N_{M_1,M_2}^{M_3}>0,$
		then $g_3=g_1g_2$
		(cf. \cite{xxp}, \cite{dlxy}). Consequently, we will always assume
		\begin{eqnarray*}
			g_3=g_1g_2 .
		\end{eqnarray*}
	}\er
	
	The following property of fusion rules is given in Proposition 3.9 of \cite{dl} (see also Corollary 5.2 of \cite{h3}).
	\bp{pp 24}
	Let $g_1,g_2$ be commuting finite-order automorphisms of a vertex
	operator algebra $V$ and let $M_i$ be a $g_i$-twisted $V$-module for
	$i=1,2,3$ with $g_3=g_1g_2.$
	Then
	\begin{eqnarray}
		N_{M_1,M_2}^{M_3}
		=
		N_{M_2\circ g_1^{-1},M_1}^{M_3}
		=
		N_{M_2,M_1\circ g_2}^{M_3}.\label{14}
	\end{eqnarray}
	\ep
	
	The following results can be found in \cite{h1} and \cite{dln}.
	
	\bt{thm 25}
	Let $V$ be a simple, rational, $C_2$-cofinite and self-dual vertex
	operator algebra of CFT type, and let
	$M^0=V,M^1,\ldots,M^p$ be all inequivalent irreducible $V$-modules,
	where $p$ is a non-negative integer. Then we have
	
	\begin{enumerate}[label=\textup{(\arabic*)}, leftmargin=*,
		itemsep=0pt, topsep=0pt]
		
		\item The  $S$-matrix is symmetric and unitary.
		
		\item For $0\leq i,j,k\leq p$, the Verlinde formula holds:
		\begin{eqnarray*}
			N_{M^i,M^j}^{M^k}
			=
			\sum_{0\leq r\leq p}
			\frac{
				S_{M^i,M^r}
				S_{M^j,M^r}
				\overline{S_{M^k,M^r}}
			}{
				S_{V,M^r}
			}.
		\end{eqnarray*}
		
	\end{enumerate}
	\et

	\section{$\textit{S}$-Matrices}

	In this section, we assume that $V$ is a simple, rational, $C_2$-cofinite
	and self-dual vertex operator algebra of CFT type. Let $G=\langle a\rangle\times\langle b\rangle\cong C_p\times C_p$ be an abelian subgroup of $\operatorname{Aut}(V)$, where $p$ is prime and $a,b$ each have order $p$. By Theorem~\ref{thm 11}, the fixed-point subalgebra $V^G$ is also a
	simple, rational, $C_2$-cofinite and self-dual vertex operator algebra of
	CFT type. Moreover, Proposition~\ref{pp 12} implies that $V$ is $g$-rational
	for any $g\in G$. The purpose of this section is to investigate the relationship between the
	$S$-matrices of $V$ and its fixed-point subalgebra $V^G$.
	
	We first recall some results about irreducible $V^G$-modules from
	\cite{drx1}.
	Let $M$ be an irreducible $g$-twisted $V$-module. Recall that
	\begin{eqnarray*}
		G_M=\{h\in G\mid M\circ h\cong M\}
	\end{eqnarray*}
	is the subgroup of $G$. Recall from Section~2.2 that there exists a projective representation $\varphi_M$ of $G_M$ on $M$,
	we know that $\alpha_M\in Z^2(G_M,\mathbb C^\times)$ be the
	corresponding $2$-cocycle. 
	Let
	$$
	\mathbb C^{\alpha_M}[G_M]
	=\bigoplus_{h\in G_M}\mathbb C\bar h
	$$
	be the twisted group algebra with multiplication
	$
	\bar h\bar k=\alpha_M(h,k)\bar {hk}.
	$
	The algebra $\mathbb C^{\alpha_M}[G_M]$ is semisimple.
	Moreover, the operators $\varphi(h)$ make $M$ a
	$\mathbb C^{\alpha_M}[G_M]$-module.

	Let $\psi_M$ be another projective representation of $G_M$ on $M$. By Schur's lemma,
	$\psi_M(h)=c(h)\varphi_M(h)$ for $h\in G_M$ and $c(h)\in\mathbb C^\times$ with
	$c(1)=1$. Their cocycles satisfy
	\[
	\beta_M(h,k)
	=\frac{c(h)c(k)}{c(hk)}\,\alpha_M(h,k)
	\quad \text{for}\; h,k\in G_M.
	\]
	Since the factor is a coboundary (cf. \cite{da}), the class
	$[\alpha_M]\in H^2(G_M,\mathbb C^\times)$ is independent of the choice
	of projective representation. Moreover, $[\alpha_M]=1$ if and only if
	$\varphi_M$ can be rescaled to a linear representation of $G_M$.
	
	The following lemma gives a sufficient condition for $[\alpha_M]$ to be trivial.
	\bl{lem 3.1}
		Let $G$ be a finite abelian group. For $g\in G$, let $M$ be an irreducible $g$-twisted $V$-module. If $G_M/\langle g\rangle$ is cyclic, then
		$$
		[\alpha_M]=1
		\quad\text{in }H^2(G_M,\mathbb C^\times).
		$$
		Equivalently, the projective representation $\varphi_M$ can be rescaled to be a representation of $G_M$.
	\el
	
	\begin{proof}
		For $h,k\in G_M$, we set
		$$
		B_M(h,k)=\frac{\alpha_M(h,k)}{\alpha_M(k,h)}.
		$$
		Since $G_M$ is abelian and $\alpha_M$ a normalized $2$-cocycle, for each fixed $k\in G_M$, the map $h\mapsto B_M(h,k)$ is a group homomorphism from $G_M$ to $\mathbb{C}^{\times}$, and for each fixed $h\in G_M$, the map $k\mapsto B_M(h,k)$ is also a group homomorphism. Moreover, $B_M(h,h)=1$ for every $h\in G_M$.
		
		We first show that 
		$B_M(g,h)=1$ for every $h\in G_M$. 
		Since
		$\varphi_M(g)$ commutes with $\varphi_M(h)$ for every $h\in G_M$,
		we have
		\[
		\alpha_M(g,h)\varphi_M(gh)
		=\varphi_M(g)\varphi_M(h)
		=\varphi_M(h)\varphi_M(g)
		=\alpha_M(h,g)\varphi_M(gh),
		\]
		and hence $B_M(g,h)=1$.
		
		Since $B_M(g,h)=1$ for every $h\in G_M$, the pairing $B_M$ induces a well-defined alternating bicharacter on $G_M/\langle g\rangle$, given by
		\[
		\overline{B}_M(h\langle g\rangle,k\langle g\rangle)=B_M(h,k)
		\quad \text{for}\,h,k\in G_M.
		\] If this quotient $G_M/\langle g\rangle$ is
		generated by $\bar h$, then
		$$
		\overline{B}_M(\bar h^{\,i},\bar h^{\,j})
		=\overline{B}_M(\bar h,\bar h)^{ij}=1
		$$
		for all integers $i,j$. Thus $B_M(h,k)=1$ for $h,k\in G_M$.

		It remains to show that 
		$[\alpha_M]=1$. Let $\{\bar h\mid h\in G_M\}$ be the standard basis
		of the twisted group algebra $\mathbb C^{\alpha_M}[G_M]$ with
		\[
		\bar h\bar k=\alpha_M(h,k)\bar {hk},
		\quad \bar e=1.
		\]
		Since $\bar h\bar k=B_M(h,k)\bar k\bar h$, the elements $\bar h$ commute
		pairwise. Write
		\[
		G_M=\prod_{i=1}^r\langle h_i\rangle,
		\quad |h_i|=m_i.
		\]
		For each $i$, there is an $a_i\in\mathbb C^\times$ such that
		$\bar {h_i}^{m_i}=a_i \bar e$. Choose $c_i\in\mathbb C^\times$ with
		$c_i^{m_i}=a_i^{-1}$ and set $v_i=c_i \bar {h_i}$. Then
		\[
		v_i^{m_i}=\bar e,
		\quad v_iv_j=v_jv_i.
		\]
		Consequently,
		\[
		s:G_M\longrightarrow\bigl(\mathbb C^{\alpha_M}[G_M]\bigr)^\times,
		\quad
		s\!\left(\prod_{i=1}^r h_i^{q_i}\right)
		=\prod_{i=1}^r v_i^{q_i},
		\]
		is a well-defined group homomorphism. For each $h\in G_M$,
		$s(h)=b(h)\bar h$ for some $b(h)\in\mathbb C^\times$. Hence
		\[
		b(h)b(k)\alpha_M(h,k)\bar {hk}
		=s(h)s(k)
		=s(hk)
		=b(hk)\bar {hk},
		\]
		so that
		\[
		\alpha_M(h,k)=\frac{b(hk)}{b(h)b(k)}.
		\]
		Thus $\alpha_M$ is a coboundary, and $[\alpha_M]=1$.
	\end{proof}

	\br{remark 3.2}{\em If $G=C_p\times C_p$ and $g\in G_M$ with $g\neq 1$,
		we have
		$$
		G_M/\langle g\rangle\cong
		\begin{cases}
			\{1\}, & \text{if }G_M=\langle g\rangle,\\
			C_p, & \text{if }G_M=G.
		\end{cases}
		$$
		In either case, $G_M/\langle g\rangle$ is cyclic. 
		Thus Lemma~\ref{lem 3.1} yields
		$[\alpha_M]=1$ in $H^2(G_M,\mathbb C^\times)$.
	}\er

	Let $\Lambda_{G_M, \alpha_M}$ be the set of irreducible characters
	$\lambda$ of $\mathbb C^{\alpha_M}[G_M]$, and let $W_\lambda$
	denote the corresponding simple module. Write $M^\lambda$
	for the sum of all simple
	$\mathbb C^{\alpha_M}[G_M]$-submodules of $M$ isomorphic to
	$W_\lambda$. Then
	\begin{eqnarray}
	M=\bigoplus_{\lambda\in\Lambda_{G_M, \alpha_M}}M^\lambda
	=\bigoplus_{\lambda\in\Lambda_{G_M, \alpha_M}}
	W_\lambda\otimes M_\lambda,\label{3.1a}
	\end{eqnarray}
	where the multiplicity space $M_\lambda$ is a $V^G$-module (cf.\cite{drx1}).

	Suppose that $g\neq 1$. By Remark \ref{remark 3.2} we have
	$[\alpha_M]=1$. After rescaling the projective representation $\varphi_M$,
	we may regard it as a representation of $G_M$.
	Consequently, every irreducible representation of $G_M$ is
	one-dimensional, and the decomposition of $M$ as a
	$V^G$-module takes the form
	$$
	M
	=\bigoplus_{\lambda\in\operatorname{Irr}{(G_M)}}M_\lambda,
	$$
	where $\operatorname{Irr}{(G_M)}=\Lambda_{G_M, \alpha_M}$ denotes the set of all irreducible characters of $G_M$ and
	$$
	M_\lambda
	=\{w\in M\mid
	\varphi_M(h)w=\lambda(h)w
	\text{ for all }h\in G_M\}.
	$$

	The following results about  $V^G$-modules were established
	in \cite{dy} and \cite{mt} (see also \cite{drx1}, \cite{drx2}).

	\bt{thm 3.3}
	Let $M$ be an irreducible $g_1$-twisted $V$-module and  $N$  an irreducible $g_2$-twisted $V$-module. Then
	
	\begin{enumerate}[label=\textup{(\arabic*)}, leftmargin=*,
		itemsep=0pt, topsep=0pt]
		
		\item $M_{\lambda}$ is nonzero for any $\lambda \in \Lambda_{G_M, \alpha_M}$.
		
		\item Each $M_{\lambda}$ is an irreducible $V^G$-module.
		
		\item $M_{\lambda}$ and $M_{\gamma}$ are equivalent
		$V^G$-modules if and only if $\lambda=\gamma$.
		
		\item If $M$ and $N$ are not in the same $G$-orbit, namely, $M$ and $N\circ g$ are inequivalent for all $g\in G$, then
		$M_{\lambda}$ and $N_{\gamma}$ are inequivalent
		$V^G$-modules for any $\lambda \in \Lambda_{G_M, \alpha_M}$ and $\gamma \in \Lambda_{G_N, \alpha_N}$.
	\end{enumerate}
	\et

	Following \cite{drx1} and \cite{drx2} , the group $G$ acts on the set of all
	twisted modules
	\begin{eqnarray*}
		\mathcal{S}
		=
		\bigcup_{g\in G}\mathcal{M}(g)
	\end{eqnarray*}
	by $M\mapsto M\circ h \quad \text{for}\,h\in G.$
	For any $h\in G$, $M\circ h$ is isomorphic to $M$ as a
	$V^G$-module. Furthermore, the orbit of $M$ has cardinality $|M\circ G|=[G:G_M].$
	
	Note that if $M$ is an irreducible $g$-twisted $V$-module with
	$G_M=\{1\}$, then $g=1$. We now adopt the notation introduced in \cite{js}. To describe the stabilizer group $G_M$ of
	$M$, we introduce the following notation:
	\begin{eqnarray*}
		\mathcal{M}_H(g)
		=
		\{M\in \mathcal{M}(g)\mid G_M=H\},
	\end{eqnarray*}
	where $\langle g\rangle\leq H\leq G$.
	Therefore, we have a disjoint union $\mathcal{M}(g)=\bigcup_{g \in H\leq G}\mathcal{M}_H(g)$.
	Clearly, $G_M=G_{M\circ h}$ for any $h\in G$. Thus, $\mathcal{M}_H(g)$ admits a decomposition into $G$-orbits:
	\begin{eqnarray*}
		\mathcal{M}_H(g)
		=
		\bigcup_{j\in J_{g,H}} \mathcal{O}_{g,H,j}.
	\end{eqnarray*}
	For each orbit $\mathcal{O}_{g,H,j}$, we fix an orbit representative $M^{g,H,j}$. Then we have
	\begin{eqnarray}
		\mathcal{O}_{g,H,j}=\{M^{g,H,j}\circ f\mid f\in G \}. \label{3.1}
	\end{eqnarray}
	Here, $\mathcal{O}_{g,H,j}$ denotes the equivalence class under the
	action of $G$. In fact, the elements $f$ in (\ref{3.1}) can
	be chosen as representatives of the cosets in $G/H$.

	We decompose $M^{g,H,j}$ according to (\ref{3.1a}) as follows:
	\begin{eqnarray}
		M^{g,H,j}
		=
		\bigoplus_{\lambda\in\Lambda_{H, \alpha_{M^{g,H,j}}}}
		W^{g,H,j}_\lambda\otimes M^{g,H,j}_\lambda.\label{3.3}
	\end{eqnarray}
	Now, for each subgroup $H$ of $G$, we define
	\begin{eqnarray*}
		\mathcal{S}_H
		=
		\bigcup_{\substack{\langle g\rangle\leq H}}
		\mathcal{M}_H(g).
	\end{eqnarray*}
	Then the set of all twisted and untwisted modules can be decomposed as
	\begin{eqnarray*}
		\mathcal{S}=\bigcup_{g\in G}\mathcal{M}(g)
		=
		\bigcup_{\substack{H\leq G}}
		\mathcal{S}_H.
	\end{eqnarray*}

	The following result gives a classification of irreducible
	$V^G$-modules (cf. Theorem 3.3 of \cite{drx1}).
	
	\bt{thm 3.4} Let $V$ be a simple, rational, $C_2$-cofinite, and self-dual
	vertex operator algebra of CFT type. Let $G=\langle a\rangle\times\langle b\rangle\cong C_p\times C_p$ be an abelian subgroup of $\operatorname{Aut}(V)$, where $p$ is prime and $a,b$ each have order $p$.
	Then the set
	\begin{eqnarray*}
		\{M_{\lambda}^{g,H,j}\mid g\in G,\
		\langle g\rangle\leq H\leq G,\
		j\in J_{g,H},\
		\lambda\in\Lambda_{H, \alpha_{M^{g,H,j}}}\}
	\end{eqnarray*}
	forms a complete list of inequivalent irreducible $V^G$-modules.
	\et

	We next recall some facts about the $S$-matrix of $V^G$
	from \cite{drx2}.
	For an irreducible $g$-twisted $V$-module $M$, set $\mathcal{O}_M=\{M\circ h\mid h\in G\}$,
	which is the orbit of $M$ under the action of $G$.
	Let $g_1,g_2\in G$, and let $M^i$ be an irreducible
	$g_i$-twisted $V$-module for $i=1,2$. Define
	$C_{M^1,M^2}$ to be an least subset of $G$ such that
	\begin{eqnarray*}
		\{M^2\circ k\mid k\in C_{M^1,M^2}\}
		=
		\mathcal{O}_{M^2}
		\cap
		\left(
		\bigcup_{h\in G_{M^1}}
		\mathcal{M}(h,g_1^{-1})
		\right).
	\end{eqnarray*}

	The following lemma follows immediately from the above definition (cf. \cite{js}).
	\bl{lemma 3.5}
	Let $M^1$ and $M^2$ be irreducible $g_1$-twisted and
	$g_2$-twisted $V$-modules, respectively. Then
	\begin{eqnarray*}
		C_{M^1,M^2}
		=
		\begin{cases}
			\text{a set of representatives for the cosets of }G/G_{M^2},
			& g_2\in G_{M^1},\ g_1\in G_{M^2},\\
			\emptyset,
			& \text{otherwise}.
		\end{cases}
	\end{eqnarray*}
	\el

	The following result relates the $S$-matrix of $V^G$ to the
	$S$-matrix associated with the orbifold theory of $V$. It follows from
	Lemma~\ref{lemma 3.5} and Corollary 5.4 of \cite{drx2}.
	
	\bt{thm 3.6}
	Let \(V\) be a simple, rational, \(C_2\)-cofinite, self-dual vertex operator algebra of CFT type.
	Let $G=\langle a\rangle\times\langle b\rangle\cong C_p\times C_p$ be an abelian subgroup of $\operatorname{Aut}(V)$, where $p$ is prime and $a,b$ each have order $p$. Suppose that $M^i$ is an irreducible
	$g_i$-twisted $V$-module for $i=1,2$. Then we have
	\[
	S_{M^1_{\lambda}, M^2_{\gamma}} =
	\begin{cases}
		\dfrac{\overline{\lambda(\overline {g_2})}\gamma(\overline {g_1^{-1}})}{|G_{M^1}|}\sum_{k \in C_{M^1,M^2}}S_{M^1,M^2\circ k},
		& g_2\in G_{M^1},\ g_1\in G_{M^2}, \\[1.2ex]
		0, & \text{otherwise},
	\end{cases}
	\]
	where \(\lambda \in \Lambda_{G_{M^1}, \alpha_{M^1}}\) and \(\gamma \in \Lambda_{G_{M^2}, \alpha_{M^2}}\).
	\et

	We now derive a vanishing property of the $S$-matrix.
	\bc{cor 3.7}
		Let $G=C_p\times C_p$, where $p$ is prime. Suppose that
		$M\in\mathcal M(g)$ with $g\neq 1$, and that
		$N\in\mathcal M(1)$ satisfies $G_N=G$ and
		$[\alpha_N]\neq 1$. Then, for every
		$\lambda\in\Lambda_{G_M, \alpha_M}$ and $\gamma\in\Lambda_{G_N, \alpha_N}$, we have 
		\[
		S_{M_\lambda,N_\gamma}=0.
		\]
	\ec
	
	\begin{proof}
				Since $G_N=G$, the cocycle $\alpha_N$ is defined on $G$.
				Choose $h\in G$ such that
				$G=\langle g\rangle\times\langle h\rangle$, and set
				$\zeta=e^{\frac{2\pi\sqrt{-1}}{p}}$. The formula
				\cite[Proposition~2.2.12]{da}
				(see also \cite[Exercise~2.13.2]{ka}) therefore gives
				\begin{equation}
					H^2(G,\mathbb C^\times)
					\cong
					\operatorname{Hom}
					\bigl(C_p\otimes C_p,\mathbb C^\times\bigr)
					\cong C_p.\label{cor3.7 1}
				\end{equation}
				By \cite[Lemma~3.1.17]{da}, the function
				\begin{equation}\label{cor3.7 2}
					\mu(g^rh^s,g^uh^v)=\zeta^{su}
					\quad\text{for}\, r,s,u,v\in\mathbb Z/p\mathbb Z
				\end{equation}
				is a $2$-cocycle. So the $B_\mu$ satisfies
				\[
				B_\mu(g,h)
				=\frac{\mu(g,h)}{\mu(h,g)}
				=\zeta^{-1}.
				\]
				The classes $[\mu^j]$, $0\leq j<p$, are therefore
				distinct and exhaust
				$H^2(G,\mathbb C^\times)$. Since $[\alpha_N]\neq1$,
				we have $[\alpha_N]=[\mu^j]$ for some
				$j\not\equiv0\pmod p$. Writing $k\equiv-j\pmod p$, we obtain
				\begin{equation}\label{cor3.7 3}
					B_N(g,h)=\zeta^k
					\quad\text{for}\, k\not\equiv0\pmod p.
				\end{equation}
				
				Define the radical of $B_N$ by
				\[
				\operatorname{Rad}(B_N)
				=\{x\in G\mid B_N(x,y)=1
				\text{ for all }y\in G\}.
				\]
				If $x=g^rh^s\in\operatorname{Rad}(B_N)$, then
				\[
				1=B_N(x,g)=\zeta^{-ks},
				\quad
				1=B_N(x,h)=\zeta^{kr}.
				\]
				Since $k\not\equiv0\pmod p$, we have
				$r\equiv s\equiv0\pmod p$. Hence
				$\operatorname{Rad}(B_N)=\{1\}$. In particular,
				$g^{-1}\neq1$, so there exists $y\in G$ such that
				\[
				B_N(y,g^{-1})\neq1.
				\]
				
				Let $\bar x$ denote the basis element of
				$\mathbb C^{\alpha_N}[G]$ corresponding to $x\in G$,
				and let $\rho_\gamma$ be an irreducible representation
				of this algebra with character $\gamma$. The identity
				\[
				\bar y\,\overline{g^{-1}}
				=B_N(y,g^{-1})\,\overline{g^{-1}}\,\bar y
				\]
				and the invertibility of $\bar y$ imply that
				\[
				\rho_\gamma(\bar y)
				\rho_\gamma(\overline{g^{-1}})
				\rho_\gamma(\bar y)^{-1}
				=
				B_N(y,g^{-1})
				\rho_\gamma(\overline{g^{-1}}).
				\]
				Taking traces gives
				\[
				\gamma(\overline{g^{-1}})
				=
				B_N(y,g^{-1})
				\gamma(\overline{g^{-1}}).
				\]
				Since $B_N(y,g^{-1})\neq1$, it follows that
				$\gamma(\overline{g^{-1}})=0$.
				
				Finally, 
				Theorem~\ref{thm 3.6} yields
				\[
				S_{M_\lambda,N_\gamma}
				=
				\frac{\overline{\lambda(\bar 1)}\,
					\gamma(\overline{g^{-1}})}
				{|G_M|}\,S_{M,N}
				=0.
				\]
				This completes the proof.		
		\end{proof}

	\section{Fusion Rules}
	In this section, we assume that $V$ is a simple, rational, $C_2$-cofinite
	and self-dual vertex operator algebra of CFT type. Let $G=\langle a\rangle\times\langle b\rangle\cong C_p\times C_p$ be an abelian subgroup of $\operatorname{Aut}(V)$, where $p$ is prime and $a,b$ each have order $p$. We will establish a relationship between the fusion
	rules of $V$ and  $V^G$.
	
	We first recall the following result from \cite{dl}.	
	\bp{pp 4.1}
	Let $g_1,g_2,g_3\in G$, and $M^i$ be an irreducible
	$g_i$-twisted $V$-module for $i=1,2,3$. Then for any $h\in G$,
	we have
	\begin{eqnarray*}
		N^{M^3\circ h}_{M^1\circ h,M^2\circ h}
		=
		N^{M^3}_{M^1,M^2}.
	\end{eqnarray*}
	\ep

	The proofs of the following three results are similar to those of Proposition~4.2, Theorem~4.3 and Corollary~4.4 in \cite{js}, respectively.
	\bp{pp 4.2}
	Let $\mathcal{F}:\mathcal{C}_{V^G}\to\operatorname{Rep}(V)$
	be the functor defined in Theorem~$\mathrm{\ref{thm 18}}$. For
	$g\in G$, $\langle g\rangle\leq H\leq G$ and
	$j\in J_{g,H}$, let $M^{g,H,j}$ represent the orbit
	$\mathcal{O}_{g,H,j}$. By \eqref{3.1a}, $M^{g,H,j}$ admits the following decomposition
	\begin{equation*}
		M^{g,H,j}=
		\bigoplus_{\lambda\in\Lambda_{H, \alpha_{M^{g,H,j}}}}
		W^{g,H,j}_\lambda\otimes M^{g,H,j}_\lambda.
	\end{equation*}
	Then, for every $\lambda\in\Lambda_{H, \alpha_{M^{g,H,j}}}$,
	\begin{equation*}
		\mathcal{F}\bigl(M^{g,H,j}_\lambda\bigr)
		=
		(\dim W^{g,H,j}_\lambda)\bigoplus_{W\in\mathcal{O}_{g,H,j}}
		W.
	\end{equation*}
	\ep

	\bt{thm 4.3}
	Let $M^i\in\mathcal{M}(g_i)$, where $g_i\in G$ and
	$i=1,2,3$.
	For each $\lambda_i\in\Lambda_{G_{M^i}, \alpha_{M^i}}$, let
	$W_{\lambda_i}$ be the corresponding irreducible module
	of $\mathbb{C}^{\alpha_{M^i}}[G_{M^i}]$ and set
	$d_{\lambda_i}=\dim W_{\lambda_i}$. Then, for any
	$\lambda_1\in\Lambda_{G_{M^1}, \alpha_{M^1}}$ and
	$\lambda_2\in\Lambda_{G_{M^2}, \alpha_{M^2}}$, we have
	\begin{equation*}
		d_{\lambda_1}d_{\lambda_2}
		\sum_{\substack{U\in\mathcal{O}_{M^1}\\
				W\in\mathcal{O}_{M^2}}}
		N^{M^3}_{U,W}
		=
		\sum_{\lambda_3\in\Lambda_{G_{M^3}, \alpha_{M^3}}}
		d_{\lambda_3}
		N^{M^3_{\lambda_3}}_
		{M^1_{\lambda_1},M^2_{\lambda_2}}.
	\end{equation*}
	\et

	\bc{cor 4.4}
	Let $M^i\in\mathcal{M}(g_i)$ for $i=1,2,3$, where
	$g_1$ and $g_2$ generate $G$ and $g_3=g_1g_2$.
	Let $\lambda_0$ denote the trivial character of $G$. 
	\\$\mathrm{(1)}$ If $M^1,M^2\in \mathcal{S}_G$, then
	\begin{equation*}
		N^{M^3}_{M^1,M^2}
		=
		\sum_{\lambda_3\in\operatorname{Irr}(G_{M^3})}
		N^{M^3_{\lambda_3}}_{M^1_{\lambda_0},M^2_{\lambda_0}}.
	\end{equation*}
	\\$\mathrm{(2)}$ If $M^1,M^3\in \mathcal{S}_G$
	but $M^2$ is not, then
	\begin{equation*}
		N^{M^3}_{M^1,M^2}
		=
		\frac{1}{p}
		\sum_{\lambda_3\in\operatorname{Irr}(G)}
		N^{M^3_{\lambda_3}}_{M^1_{\lambda_0},M^2_{\lambda_2}},
	\end{equation*}
	where $\lambda_2\in\operatorname{Irr}(G_{M^2})$.
	\\$\mathrm{(3)}$ If $M^2,M^3\in \mathcal{S}_G$
	but $M^1$ is not, then
	\begin{equation*}
		N^{M^3}_{M^1,M^2}
		=
		\frac{1}{p}
		\sum_{\lambda_3\in\operatorname{Irr}(G)}
		N^{M^3_{\lambda_3}}_{M^1_{\lambda_1},M^2_{\lambda_0}},
	\end{equation*}
	where $\lambda_1\in\operatorname{Irr}(G_{M^1})$.
	\\$\mathrm{(4)}$ If only $M^1\in \mathcal{S}_G$, then
	\begin{equation*}
		N^{M^3}_{M^1,M^2}
		=
		\frac{1}{p}
		\sum_{\lambda_3\in\operatorname{Irr}(G_{M^3})}
		N^{M^3_{\lambda_3}}_{M^1_{\lambda_0},M^2_{\lambda_2}},
	\end{equation*}
	where $\lambda_2\in\operatorname{Irr}(G_{M^2})$.
	\\$\mathrm{(5)}$ If only $M^2\in \mathcal{S}_G$, then
	\begin{equation*}
		N^{M^3}_{M^1,M^2}
		=
		\frac{1}{p}
		\sum_{\lambda_3\in\operatorname{Irr}(G_{M^3})}
		N^{M^3_{\lambda_3}}_{M^1_{\lambda_1},M^2_{\lambda_0}},
	\end{equation*}
	where $\lambda_1\in\operatorname{Irr}(G_{M^1})$.
	\\$\mathrm{(6)}$ If only $M^3\in \mathcal{S}_G$, then
	\begin{equation*}
		N^{M^3}_{M^1,M^2}
		=
		\frac{1}{p^2}
		\sum_{\lambda_3\in\operatorname{Irr}(G)}
		N^{M^3_{\lambda_3}}_{M^1_{\lambda_1},M^2_{\lambda_2}},
	\end{equation*}
	where $\lambda_1\in\operatorname{Irr}(G_{M^1})$ and
	$\lambda_2\in\operatorname{Irr}(G_{M^2})$.
	\ec

	\section{Twisted Verlinde Formula}
	In this section, we study the twisted Verlinde formula for the
	action of $G=C_p\times C_p$ on $V$. Throughout, $V$ is assumed
	to be a simple, rational, $C_2$-cofinite and self-dual vertex
	operator algebra of CFT type. Let
	$G=\langle a\rangle\times\langle b\rangle \cong C_p\times C_p
	\unlhd\operatorname{Aut}(V)$, where $p$ is prime and both $a$
	and $b$ have order $p$. Since $G$ is solvable,
	Theorem~\ref{thm 11} implies that $V^G$ is also a simple,
	rational, $C_2$-cofinite and self-dual vertex operator algebra
	of CFT type. Moreover, Proposition~\ref{pp 12} shows that $V$
	is $g$-rational for every $g\in G$. The aim of this section is to prove the following two twisted Verlinde formulae for vertex operator algebras.
	
	In the next two Theorems, we may assume that
	$\langle g_1,g_2\rangle=G$. Indeed, if $\langle g_1,g_2\rangle\neq G$, then either
	$g_1=g_2=1$, in which case the Verlinde formula
	in Theorem~\ref{thm 25}(2) applies, or
	$\langle g_1,g_2\rangle$ is cyclic of order $p$.
	In the latter case, $g_3=g_1g_2$ also belongs to this
	subgroup, and the twisted Verlinde formula follows from
	\cite{dl} (see also \cite{js}). Under this assumption,
	$g_i\neq1$ for $i=1,2,3$.
	
	\bt{thm 5.1}
	Assume that $V$ is a simple, rational, $C_2$-cofinite and self-dual vertex
	operator algebra of CFT type. Let $G=\langle a\rangle\times\langle b\rangle\cong C_p\times C_p$ be an abelian subgroup of $\operatorname{Aut}(V)$, where $p$ is prime and $a,b$ each have order $p$. Let
	$g_1,g_2,g_3\in G$ be automorphisms of $V$ such that
	$\langle g_1,g_2\rangle=G$, and $g_3=g_1g_2$. For any
	$M^i\in\mathcal{M}(g_i)$ for $i=1,2,3$, assume that
	$G_{M^i}=G$ for at least one $i\in\{1,2,3\}$. Set $\mathcal{M}(1;g_1,g_2)=\mathcal{M}(1,g_1)\cap \mathcal{M}(1,g_2)$  and define
	\begin{eqnarray*}
		\mathcal{W}_+
		=
		\{W\in\mathcal{M}(1;g_1,g_2)\mid[\alpha_W]=1\}.
	\end{eqnarray*}
	Then we have
	\begin{eqnarray*}
		N^{M^3}_{M^1,M^2}
		=
		\sum_{W\in\mathcal{W}_+}
		\frac{
			S_{M^1,W}S_{M^2,W}\overline{S_{M^3,W}}
		}
		{S_{V,W}} .
	\end{eqnarray*}
	\et
	
	The following theorem gives the corresponding formula when none of the three twisted modules is $G$-stable.
	\bt{thm 5.2}
	Assume that $V$ is a simple, rational, $C_2$-cofinite and self-dual vertex
	operator algebra of CFT type. Let $G=\langle a\rangle\times\langle b\rangle\cong C_p\times C_p$ be an abelian subgroup of $\operatorname{Aut}(V)$, where $p$ is prime and $a,b$ each have order $p$. Let
	$g_1,g_2,g_3\in G$ be automorphisms of $V$ such that
	$\langle g_1,g_2\rangle=G$, and $g_3=g_1g_2$. For any
	$M^i\in\mathcal{M}(g_i)$ for $i=1,2,3$, suppose that
	$G_{M^i}\neq G$ for $i=1,2,3$. Set $\mathcal{M}(1;g_1,g_2)=\mathcal{M}(1,g_1)\cap \mathcal{M}(1,g_2)$  and define
	\begin{eqnarray*}
		\mathcal{W}_+
		&=&
		\{W\in\mathcal{M}(1;g_1,g_2)\mid[\alpha_W]=1\},\\
		\mathcal{W}_-
		&=&
		\{W\in\mathcal{M}(1;g_1,g_2)\mid[\alpha_W]\neq1\}.
	\end{eqnarray*}
	Then  we have
	\begin{eqnarray*}
		N^{M^3}_{M^1,M^2}
		=
		\sum_{W\in\mathcal W_+}
		\frac{S_{M^1,W}S_{M^2,W}
			\overline{S_{M^3,W}}}{S_{V,W}}
		+
		\sum_{W\in\mathcal W_-}
		\kappa_W(g_1,g_2)
		\frac{S_{M^1,W}S_{M^2,W}
			\overline{S_{M^3,W}}}{S_{V,W}},
	\end{eqnarray*}
	where
	$
		\kappa_W(g_1,g_2)
		\in
		\begin{cases}
			\{\sqrt{-1},-\sqrt{-1}\}, & p=2,\\
			\{\xi\in\mathbb{C}^{\times}\mid \xi^p=1\}, & p>2.
		\end{cases}
	$
	\et

	\subsection{Proof of Theorem \ref{thm 5.1}}
	In this subsection, we prove Theorem~\ref{thm 5.1}. The main strategy is to apply
	the Verlinde formula for $V^G$. In Section~3, we establish a relation
	between the $S$-matrix arising from the orbifold theory of $V$ and the
	$S$-matrix of $V^G$. In Section~4, we establish a relation between the
	fusion rules of twisted $V$-modules and those of $V^G$-modules. These
	relations allow us to derive the twisted Verlinde formula from the
	ordinary Verlinde formula for $V^G$.
	
	Throughout the following
	discussion,  we assume that $V$ is a
	simple, rational, $C_2$-cofinite and self-dual vertex operator algebra of
	CFT type, and that  $G=\langle a\rangle\times\langle b\rangle\cong C_p\times C_p$ be an abelian subgroup of $\operatorname{Aut}(V)$, where $p$ is prime and $a,b$ each have order $p$.  We use $\mathcal{I}(V^G)$ to denote the set of
	representatives of inequivalent irreducible $V^G$-modules.
	For $g\in G$, let $\mathcal{R}(g)$ be a set of representatives of the
	$G$-orbits on $\mathcal{M}(g)$. For a subgroup $H\leq G$, define
	$\mathcal{R}_{H}(g)$ to be the subset of $\mathcal{R}(g)$ consisting of
	irreducible $g$-twisted $V$-modules $M$ whose stabilizer subgroup is
	$G_M=H$. For $g_1,g_2\in G$, set $\mathcal{M}(1;g_1,g_2)=\mathcal{M}(1,g_1)\cap \mathcal{M}(1,g_2)$  and define
	\begin{eqnarray}
		\mathcal{W}_+
		=
		\{W\in\mathcal{M}(1;g_1,g_2)\mid[\alpha_W]=1\}.\label{5.1}
	\end{eqnarray}

	We recall the following lemma from \cite{drx2}.
	\bl{lem 5.3}
	Let $M\in\mathcal{M}(g,h)$ for $g,h\in G$, and assume that
	$N\in\mathcal{M}(h,g^{-1})$. Then, for any $k\in G$, we have $S_{M,N}=S_{M\circ k,N\circ k}.$
	\el

	 We first consider the case that $M^1, M^2, M^3\in \mathcal{S}_G$.
	
	\bp{pp 5.4}
	Let
	$g_1,g_2,g_3\in G$ be automorphisms of $V$ such that
	$\langle g_1,g_2\rangle=G$ and $g_3=g_1g_2$. 
	Then for any
	$M^i\in\mathcal{M}(g_i)\cap \mathcal{S}_G$ for $i=1,2,3$, we have
	\begin{eqnarray*}
		N^{M^3}_{M^1,M^2}
		=
		\sum_{W\in\mathcal{W}_+}
		\frac{
			S_{M^1,W}S_{M^2,W}\overline{S_{M^3,W}}
		}
		{S_{V,W}} .
	\end{eqnarray*}
	\ep
	
	\begin{proof}
		Since $\langle g_1,g_2\rangle=G$, all three elements
		$g_1,g_2,g_3$ are nontrivial. By Remark~\ref{remark 3.2},
		the 2-cocycles associated with $M^1,M^2,M^3$ are trivial.
		Let $\lambda_0$ denote the trivial character of $G$.
		Corollary~\ref{cor 4.4}(1) gives
		\begin{eqnarray*}
			N^{M^3}_{M^1,M^2}
			=
			\sum_{\gamma\in\operatorname{Irr}(G)}
			N^{M^3_\gamma}_{M^1_{\lambda_0},M^2_{\lambda_0}}.
		\end{eqnarray*}
		Applying the Verlinde formula in Theorem~\ref{thm 25}(2)
		and the classification in Theorem~\ref{thm 3.4}, we obtain
		\begin{eqnarray}
			N^{M^3}_{M^1,M^2}
			=
			\sum_{\gamma\in\operatorname{Irr}(G)}
			\sum_{t\in G}\sum_{W\in\mathcal R(t)}
			\sum_{\lambda\in\Lambda_{G_W, \alpha_W}}
			\frac{
				S_{M^1_{\lambda_0},W_\lambda}
				S_{M^2_{\lambda_0},W_\lambda}
				\overline{S_{M^3_\gamma,W_\lambda}}
			}{
				S_{V^G,W_\lambda}
			}.\label{pp5.4 1}
		\end{eqnarray}
		
		By Theorem~\ref{thm 3.6}, a summand vanishes unless
		$g_1,g_2\in G_W$. Since $g_1$ and $g_2$ generate $G$,
		this condition implies $G_W=G$. If $[\alpha_W]\neq1$,
		Corollary~\ref{cor 3.7} gives
		$S_{M^1_{\lambda_0},W_\lambda}=0$. Thus only modules
		$W$ with $G_W=G$ and $[\alpha_W]=1$ contribute.
		
		For such a module $W\in\mathcal R(t)$, we have
		$\Lambda_{G_W, \alpha_{W}}=\operatorname{Irr}(G)$. Since $G_{M^i}=G_W=G$,
		Lemma~\ref{lemma 3.5} and Theorem~\ref{thm 3.6} yield
		\begin{eqnarray*}
			S_{M^i_{\lambda_0},W_\lambda}
			&=&
			\frac{\lambda(g_i^{-1})}{|G|}S_{M^i,W}
			\quad \text{for}\,i=1,2,\\
			S_{M^3_\gamma,W_\lambda}
			&=&
			\frac{\overline{\gamma(t)}\lambda(g_3^{-1})}{|G|}
			S_{M^3,W},\\
			S_{V^G,W_\lambda}
			&=&
			\frac{1}{|G|}S_{V,W}.
		\end{eqnarray*}
		As $g_3=g_1g_2$, the character factors satisfy
		\begin{eqnarray*}
			\lambda(g_1^{-1})\lambda(g_2^{-1})
			\overline{\lambda(g_3^{-1})}=1.
		\end{eqnarray*}
		Moreover,
		\begin{eqnarray*}
			\sum_{\lambda\in\operatorname{Irr}(G)}1=|G|,
			\quad
			\sum_{\gamma\in\operatorname{Irr}(G)}\gamma(t)
			=
			\begin{cases}
				|G|, & t=1,\\
				0, & t\neq1.
			\end{cases}
		\end{eqnarray*}
		Substituting these identities into \eqref{pp5.4 1} gives
		\begin{eqnarray*}
			N^{M^3}_{M^1,M^2}
			=
			\sum_{\substack{W\in\mathcal R_G(1)\\
					[\alpha_W]=1}}
			\frac{S_{M^1,W}S_{M^2,W}
				\overline{S_{M^3,W}}}{S_{V,W}}.
		\end{eqnarray*}
		Every module in this sum has $G_W=G$, so its $G$-orbit
		contains only itself. Furthermore, for a $G$-stable
		module $W$, we have
		$W\in\mathcal M(1;g_1,g_2)$. The indexing set is
		therefore $\mathcal W_+$, as required.
	\end{proof}

	We next consider the case that $M^1, M^2\in \mathcal{S}_G$ and $M^3\not\in \mathcal{S}_G$.
	\bp{pp 5.5}
	Let
	$g_1,g_2,g_3\in G$ be automorphisms of $V$ such that
	$\langle g_1,g_2\rangle=G$ and $g_3=g_1g_2$. 
	Suppose that
	$M^i\in\mathcal{M}(g_i)\cap\mathcal{S}_G$ for $i=1,2$, and that
	$M^3\notin\mathcal{S}_G$ is an irreducible $g_3$-twisted
	$V$-module. Then we have
	\begin{eqnarray*}
		N^{M^3}_{M^1,M^2}
		=
		\sum_{W\in\mathcal{W}_+}
		\frac{
			S_{M^1,W}S_{M^2,W}\overline{S_{M^3,W}}
		}
		{S_{V,W}}.
	\end{eqnarray*}
	\ep
	
	\begin{proof}
		Since $\langle g_1,g_2\rangle=G$, the elements
		$g_1,g_2,g_3$ are nontrivial. As $M^3$ is not
		$G$-stable, we have $G_{M^3}=\langle g_3\rangle$.
		By Remark~\ref{remark 3.2}, the 2-cocycles associated
		with $M^1,M^2,M^3$ are trivial. Let $\lambda_0$
		denote the trivial character of $G$. Corollary~\ref{cor 4.4}(1)
		and Theorems~\ref{thm 25}(2) and~\ref{thm 3.4} give
		\begin{eqnarray}
			N^{M^3}_{M^1,M^2}
			=
			\sum_{\gamma\in\operatorname{Irr}(G_{M^3})}
			\sum_{t\in G}\sum_{W\in\mathcal R(t)}
			\sum_{\lambda\in\Lambda_{G_W, \alpha_{W}}}
			\frac{
				S_{M^1_{\lambda_0},W_\lambda}
				S_{M^2_{\lambda_0},W_\lambda}
				\overline{S_{M^3_\gamma,W_\lambda}}
			}{
				S_{V^G,W_\lambda}
			}.
			\label{pp5.5 1}
		\end{eqnarray}
		
		By Theorem~\ref{thm 3.6}, the summands vanish unless
		$g_1,g_2\in G_W$ and $t\in G_{M^3}$. The first condition
		implies $G_W=G$. If $[\alpha_W]\neq1$, then
		Corollary~\ref{cor 3.7} gives
		$S_{M^1_{\lambda_0},W_\lambda}=0$. Thus we need only
		consider $W\in\mathcal R_G(t)$ with $[\alpha_W]=1$
		and $t\in G_{M^3}$.
		
		For each such $W$, we have
		$\Lambda_{G_W, \alpha_{W}}=\operatorname{Irr}(G)$. Lemma~\ref{lemma 3.5}
		and Theorem~\ref{thm 3.6} yield
		\begin{eqnarray*}
			S_{M^i_{\lambda_0},W_\lambda}
			&=&
			\frac{\lambda(g_i^{-1})}{|G|}S_{M^i,W}
			\quad \text{for}\,i=1,2,\\
			S_{M^3_\gamma,W_\lambda}
			&=&
			\frac{\overline{\gamma(t)}\lambda(g_3^{-1})}
			{|G_{M^3}|}S_{M^3,W},\\
			S_{V^G,W_\lambda}
			&=&
			\frac{1}{|G|}S_{V,W}.
		\end{eqnarray*}
		Since $g_3=g_1g_2$, we have
		\begin{eqnarray*}
			\lambda(g_1^{-1})\lambda(g_2^{-1})
			\overline{\lambda(g_3^{-1})}=1.
		\end{eqnarray*}
		Also,
		\begin{eqnarray*}
			\sum_{\lambda\in\operatorname{Irr}(G)}1=|G|,
			\quad
			\sum_{\gamma\in\operatorname{Irr}(G_{M^3})}\gamma(t)
			=
			\begin{cases}
				|G_{M^3}|, & t=1,\\
				0, & t\neq1,
			\end{cases}
			\quad t\in G_{M^3}.
		\end{eqnarray*}
		Substituting into \eqref{pp5.5 1}, we obtain
		\begin{eqnarray*}
			N^{M^3}_{M^1,M^2}
			=
			\sum_{\substack{W\in\mathcal R_G(1)\\
					[\alpha_W]=1}}
			\frac{S_{M^1,W}S_{M^2,W}
				\overline{S_{M^3,W}}}{S_{V,W}}
			=
			\sum_{W\in\mathcal{W}_+}
			\frac{
				S_{M^1,W}S_{M^2,W}\overline{S_{M^3,W}}
			}
			{S_{V,W}}.
		\end{eqnarray*}
		This proves the result.
	\end{proof}
	
	We proceed to consider the case where $M^2,M^3\in\mathcal{S}_G$ and
	$M^1\notin\mathcal{S}_G$.
	\bp{pp 5.6}
	Let
	$g_1,g_2,g_3\in G$ be automorphisms of $V$ such that
	$\langle g_1,g_2\rangle=G$ and $g_3=g_1g_2$. 
	Suppose that
	$M^i\in\mathcal{M}(g_i)\cap\mathcal{S}_G$ for $i=2,3$, and that
	$M^1\notin\mathcal{S}_G$ is an irreducible $g_1$-twisted
	$V$-module. Then we have
	\begin{eqnarray*}
		N^{M^3}_{M^1,M^2}
		=
		\sum_{W\in\mathcal{W}_+}
		\frac{
			S_{M^1,W}S_{M^2,W}\overline{S_{M^3,W}}
		}
		{S_{V,W}}.
	\end{eqnarray*}
	\ep
	\begin{proof}
		Since $M^1$ is not $G$-stable, we have
		$G_{M^1}=\langle g_1\rangle$ and
		$[G:G_{M^1}]=p$. Fix
		$\lambda_1\in\operatorname{Irr}(G_{M^1})$,
		and let $\lambda_0$ be the trivial character of $G$.
		By Corollary~\ref{cor 4.4}(3),
		Theorem~\ref{thm 25}(2), and
		Theorem~\ref{thm 3.4}, we obtain
		\begin{eqnarray*}
			N^{M^3}_{M^1,M^2}
			=
			\frac{1}{p}
			\sum_{\gamma\in\operatorname{Irr}(G)}
			\sum_{t\in G}
			\sum_{W\in\mathcal R(t)}
			\sum_{\lambda\in\Lambda_{G_W, \alpha_{W}}}
			\frac{
				S_{M^1_{\lambda_1},W_\lambda}
				S_{M^2_{\lambda_0},W_\lambda}
				\overline{S_{M^3_\gamma,W_\lambda}}
			}{
				S_{V^G,W_\lambda}
			}.
		\end{eqnarray*}
		Theorem~\ref{thm 3.6} shows that a summand can be
		nonzero only if $t\in G_{M^1}$ and
		$g_1,g_2\in G_W$. Since
		$\langle g_1,g_2\rangle=G$, the latter condition
		gives $G_W=G$. If $t\neq1$, then
		$[\alpha_W]=1$ by Remark~\ref{remark 3.2};
		if $t=1$ and $[\alpha_W]\neq1$, the summand
		vanishes by Corollary~\ref{cor 3.7}.
		
		For the remaining terms, Lemma~\ref{lemma 3.5}
		and Theorem~\ref{thm 3.6} give
		\begin{eqnarray*}
			N^{M^3}_{M^1,M^2}
			&=&
			\frac{1}{p^2|G|}
			\sum_{t\in G_{M^1}}
			\sum_{\substack{W\in\mathcal R_G(t)\\
					[\alpha_W]=1}}
			\sum_{\gamma\in\operatorname{Irr}(G)}
			\sum_{\lambda\in\operatorname{Irr}(G)}\\
			&&\quad\cdot
			\overline{\lambda_1(t)}\gamma(t)
			\lambda(g_1^{-1})\lambda(g_2^{-1})
			\overline{\lambda(g_3^{-1})}
			\frac{
				S_{M^1,W}S_{M^2,W}
				\overline{S_{M^3,W}}
			}{
				S_{V,W}
			}\\
			&=&
			\frac{1}{p^2}
			\sum_{t\in G_{M^1}}
			\sum_{\substack{W\in\mathcal R_G(t)\\
					[\alpha_W]=1}}
			\overline{\lambda_1(t)}
			\left(
			\sum_{\gamma\in\operatorname{Irr}(G)}
			\gamma(t)
			\right)
			\frac{
				S_{M^1,W}S_{M^2,W}
				\overline{S_{M^3,W}}
			}{
				S_{V,W}
			}\\
			&=&
			\sum_{\substack{W\in\mathcal R_G(1)\\
					[\alpha_W]=1}}
			\frac{
				S_{M^1,W}S_{M^2,W}
				\overline{S_{M^3,W}}
			}{
				S_{V,W}
			}\\
			&=&
			\sum_{W\in\mathcal W_+}
			\frac{
				S_{M^1,W}S_{M^2,W}
				\overline{S_{M^3,W}}
			}{
				S_{V,W}
			}.
		\end{eqnarray*}
		Here the second equality uses $g_3=g_1g_2$, and the
		last uses $\langle g_1,g_2\rangle=G$.
	\end{proof}

	Combining Proposition~\ref{pp 5.6} with Proposition~\ref{pp 24},
	we can handle the case where $M^1,M^3\in\mathcal{S}_G$ and
	$M^2\notin\mathcal{S}_G$.
	\bp{pp 5.7}
	Let
	$g_1,g_2,g_3\in G$ be automorphisms of $V$ such that
	$\langle g_1,g_2\rangle=G$ and $g_3=g_1g_2$. 
	Suppose that
	$M^i\in\mathcal{M}(g_i)\cap\mathcal{S}_G$ for $i=1,3$, and that
	$M^2\notin\mathcal{S}_G$ is an irreducible $g_2$-twisted
	$V$-module. Then we have
	\begin{eqnarray*}
		N^{M^3}_{M^1,M^2}
		=
		\sum_{W\in\mathcal{W}_+}
		\frac{
			S_{M^1,W}S_{M^2,W}\overline{S_{M^3,W}}
		}
		{S_{V,W}}.
	\end{eqnarray*}
	\ep

	The preceding propositions cover the cases in which at least two of
	$M^1,M^2,M^3$ are $G$-stable. We turn to the cases in which exactly
	one of these modules is $G$-stable. We now prove the result in the case $M^1\in\mathcal{S}_G$ and
	$M^2,M^3\notin\mathcal{S}_G$.
	\bp{pp 5.8}
	Let
	$g_1,g_2,g_3\in G$ be automorphisms of $V$ such that
	$\langle g_1,g_2\rangle=G$ and $g_3=g_1g_2$. 
	Suppose that
	$M^1\in\mathcal{M}(g_1)\cap\mathcal{S}_G$, and that
	$M^i\notin\mathcal{S}_G$ is an irreducible $g_i$-twisted
	$V$-module for $i=2,3$. Then we have
	\begin{eqnarray*}
		N^{M^3}_{M^1,M^2}
		=
		\sum_{W\in\mathcal{W}_+}
		\frac{
			S_{M^1,W}S_{M^2,W}\overline{S_{M^3,W}}
		}
		{S_{V,W}}.
	\end{eqnarray*}
	\ep
	\begin{proof}
		Since $\langle g_1,g_2\rangle=G$ and
		$M^2,M^3$ are not $G$-stable, we have
		\begin{eqnarray*}
			G_{M^2}=\langle g_2\rangle,
			\quad
			G_{M^3}=\langle g_3\rangle,
			\quad
			G_{M^2}\cap G_{M^3}=\{1\}.
		\end{eqnarray*}
		By Remark~\ref{remark 3.2}, the 2-cocycles of
		$M^1,M^2,M^3$ are trivial. Let $\lambda_0$
		be the trivial character of $G$, and fix
		$\lambda_2\in\operatorname{Irr}(G_{M^2})$.
		Corollary~\ref{cor 4.4}(4) and
		Theorem~\ref{thm 25}(2) give
		\begin{eqnarray}
			N^{M^3}_{M^1,M^2}
			&=&
			\frac{1}{p}
			\sum_{\lambda_3\in\operatorname{Irr}(G_{M^3})}
			\sum_{t\in G}
			\sum_{W\in\mathcal R(t)}
			\sum_{\lambda\in\Lambda_{G_W, \alpha_{W}}}
			\frac{
				S_{M^1_{\lambda_0},W_\lambda}
				S_{M^2_{\lambda_2},W_\lambda}
				\overline{S_{M^3_{\lambda_3},W_\lambda}}
			}{
				S_{V^G,W_\lambda}
			}.
			\label{pp5.8 1}
		\end{eqnarray}
		
		By Theorem~\ref{thm 3.6}, a summand can be nonzero
		only if $g_1,g_2\in G_W$ and
		$t\in G_{M^2}\cap G_{M^3}$. Thus $G_W=G$ and $t=1$.
		Corollary~\ref{cor 3.7} eliminates the terms
		with $[\alpha_W]\neq1$. For each remaining $W$,
		Lemma~\ref{lemma 3.5} and Theorem~\ref{thm 3.6}
		yield
		\begin{eqnarray*}
			S_{M^1_{\lambda_0},W_\lambda}
			&=&
			\frac{\lambda(g_1^{-1})}{|G|}S_{M^1,W},\\
			S_{M^2_{\lambda_2},W_\lambda}
			&=&
			\frac{\lambda(g_2^{-1})}{p}S_{M^2,W},\\
			S_{M^3_{\lambda_3},W_\lambda}
			&=&
			\frac{\lambda(g_3^{-1})}{p}S_{M^3,W},\\
			S_{V^G,W_\lambda}
			&=&
			\frac{1}{|G|}S_{V,W}.
		\end{eqnarray*}
		Hence, we have
		\begin{eqnarray*}
			N^{M^3}_{M^1,M^2}
			=
			\frac{p|G|}{p^3}
			\sum_{\substack{W\in\mathcal R_G(1)\\
					[\alpha_W]=1}}
			\frac{
				S_{M^1,W}S_{M^2,W}
				\overline{S_{M^3,W}}
			}{
				S_{V,W}
			}
			=
			\sum_{W\in\mathcal W_+}
			\frac{
				S_{M^1,W}S_{M^2,W}
				\overline{S_{M^3,W}}
			}{
				S_{V,W}
			}.
		\end{eqnarray*}
		This completes the proof.
	\end{proof}
	
	We next consider the result in the case $M^2\in\mathcal{S}_G$ and
	$M^1,M^3\notin\mathcal{S}_G$.
	\bp{pp 5.9}
	Let
	$g_1,g_2,g_3\in G$ be automorphisms of $V$ such that
	$\langle g_1,g_2\rangle=G$ and $g_3=g_1g_2$. 
	Suppose that
	$M^2\in\mathcal{M}(g_2)\cap\mathcal{S}_G$, and that
	$M^i\notin\mathcal{S}_G$ is an irreducible $g_i$-twisted
	$V$-module for $i=1,3$. Then we have
	\begin{eqnarray*}
		N^{M^3}_{M^1,M^2}
		=
		\sum_{W\in\mathcal{W}_+}
		\frac{
			S_{M^1,W}S_{M^2,W}\overline{S_{M^3,W}}
		}
		{S_{V,W}}.
	\end{eqnarray*}
	\ep
	\begin{proof}
		By Proposition~\ref{pp 24} and $G_{M^2}=G$, we have
		\begin{eqnarray*}
			N^{M^3}_{M^1,M^2}
			=
			N^{M^3}_{M^2\circ g_1^{-1},M^1}
			=
			N^{M^3}_{M^2,M^1}.
		\end{eqnarray*}
		Apply Proposition~\ref{pp 5.8} to
		$(M^2,M^1,M^3)$. Since
		$\mathcal M(1;g_2,g_1)=\mathcal M(1;g_1,g_2)$,
		the resulting sum is precisely the stated formula.
	\end{proof}

	We consider the case $M^3\in\mathcal{S}_G$ and
	$M^1,M^2\notin\mathcal{S}_G$.
	\bp{pp 5.10}
	Let
	$g_1,g_2,g_3\in G$ be automorphisms of $V$ such that
	$\langle g_1,g_2\rangle=G$ and $g_3=g_1g_2$. 
	Suppose that
	$M^3\in\mathcal{M}(g_3)\cap\mathcal{S}_G$, and that
	$M^i\notin\mathcal{S}_G$ is an irreducible $g_i$-twisted
	$V$-module for $i=1,2$. Then we have
	\begin{eqnarray*}
		N^{M^3}_{M^1,M^2}
		=
		\sum_{W\in\mathcal{W}_+}
		\frac{
			S_{M^1,W}S_{M^2,W}\overline{S_{M^3,W}}
		}
		{S_{V,W}}.
	\end{eqnarray*}
	\ep
	\begin{proof}
		Since $\langle g_1,g_2\rangle=G$ and
		$M^1,M^2$ are not $G$-stable, we have
		\begin{eqnarray*}
			G_{M^1}=\langle g_1\rangle,
			\quad
			G_{M^2}=\langle g_2\rangle,
			\quad
			G_{M^1}\cap G_{M^2}=\{1\}.
		\end{eqnarray*}
		By Remark~\ref{remark 3.2}, the $2$-cocycles
		associated with $M^1,M^2,M^3$ are trivial.
		Fix $\lambda_i\in\operatorname{Irr}(G_{M^i})$
		for $i=1,2$. Corollary~\ref{cor 4.4}(6)
		and Theorems~\ref{thm 25}(2) and~\ref{thm 3.4}
		give
		\begin{eqnarray}
			N^{M^3}_{M^1,M^2}
			&=&
			\frac{1}{p^2}
			\sum_{\lambda_3\in\operatorname{Irr}(G)}
			\sum_{t\in G}
			\sum_{W\in\mathcal R(t)}
			\sum_{\lambda\in\Lambda_{G_W, \alpha_{W}}}
			\frac{
				S_{M^1_{\lambda_1},W_\lambda}
				S_{M^2_{\lambda_2},W_\lambda}
				\overline{S_{M^3_{\lambda_3},W_\lambda}}
			}{
				S_{V^G,W_\lambda}
			}.
			\label{pp5.10 1}
		\end{eqnarray}
		
		By Theorem~\ref{thm 3.6}, a summand can be
		nonzero only if $g_1,g_2\in G_W$ and
		$t\in G_{M^1}\cap G_{M^2}$. Thus $G_W=G$
		and $t=1$. Corollary~\ref{cor 3.7}
		eliminates the terms with $[\alpha_W]\neq1$.
		
		For each remaining $W$, we have
		$\Lambda_{G_W, \alpha_{W}}=\operatorname{Irr}(G)$.
		Lemma~\ref{lemma 3.5} and
		Theorem~\ref{thm 3.6} yield
		\begin{eqnarray*}
			S_{M^1_{\lambda_1},W_\lambda}
			&=&
			\frac{\lambda(g_1^{-1})}{p}S_{M^1,W},\\
			S_{M^2_{\lambda_2},W_\lambda}
			&=&
			\frac{\lambda(g_2^{-1})}{p}S_{M^2,W},\\
			S_{M^3_{\lambda_3},W_\lambda}
			&=&
			\frac{\lambda(g_3^{-1})}{|G|}S_{M^3,W},\\
			S_{V^G,W_\lambda}
			&=&
			\frac{1}{|G|}S_{V,W}.
		\end{eqnarray*}
		So, we have
		\begin{eqnarray*}
			N^{M^3}_{M^1,M^2}
			=
			\frac{|G|^2}{p^4}
			\sum_{\substack{W\in\mathcal R_G(1)\\
					[\alpha_W]=1}}
			\frac{
				S_{M^1,W}S_{M^2,W}
				\overline{S_{M^3,W}}
			}{
				S_{V,W}
			}
			=
			\sum_{W\in\mathcal W_+}
			\frac{
				S_{M^1,W}S_{M^2,W}
				\overline{S_{M^3,W}}
			}{
				S_{V,W}
			}.
		\end{eqnarray*}
		This completes the proof.
	\end{proof}
	
	Propositions~\ref{pp 5.4}-\ref{pp 5.10} cover all cases in which
	at least one of $M^1,M^2,M^3$ is $G$-stable, they complete the proof of
	Theorem~\ref{thm 5.1}.

	\subsection{Proof of Theorem \ref{thm 5.2}}
	In this subsection, we will  prove Theorem~\ref{thm 5.2}.
	When none of the three twisted modules is $G$-stable, the relation
	between fusion coefficients for twisted $V$-modules and
	$V^G$-modules first yields sums over $G$-orbits. For each $g\in G$,
	we use the orbifold $S$-matrix to construct a basis of
	the space spanned by the isomorphism classes of irreducible
	$g$-twisted modules. The products of these basis elements
	recover the individual fusion coefficients and give the
	scalars $\kappa_W(g_1,g_2)$ appearing in the formula.

	We begin with an averaged fusion formula.
	\bp{pp 5.11}
	Let $g_1,g_2,g_3\in G$ satisfy
	$\langle g_1,g_2\rangle=G$ and $g_3=g_1g_2$.
	Then, for any $M^i\in\mathcal M(g_i)$,
	$i=1,2,3$, we have
	\begin{eqnarray*}
		\sum_{j=0}^{p-1}N^{M^3}_{M^1\circ g_2^j,M^2}
		&=&
		\sum_{j=0}^{p-1}N^{M^3}_{M^1,M^2\circ g_1^j}\\
		&=&
		\sum_{j=0}^{p-1}N^{M^3\circ g_1^j}_{M^1,M^2}\\
		&=&
		p\sum_{W\in\mathcal W_+}
		\frac{S_{M^1,W}S_{M^2,W}
			\overline{S_{M^3,W}}}{S_{V,W}}.
	\end{eqnarray*}
	\ep
	
	\begin{proof}
		If $G_{M^i}=G$ for at least one
		$i\in\{1,2,3\}$, the result follows immediately
		from Propositions~\ref{pp 5.4}-\ref{pp 5.10}
		and Lemma~\ref{lem 5.3}.
		
		It remains to consider $G_{M^i}\neq G$ for
		$i=1,2,3$. Then $G_{M^i}=\langle g_i\rangle$,
		and these three subgroups are pairwise distinct.
		By Proposition~\ref{pp 4.1}, the three sums
		in the statement are equal: 
		\begin{eqnarray*}
			\sum_{j=0}^{p-1}N^{M^3}_{M^1\circ g_2^j,M^2}
			=
			\sum_{j=0}^{p-1}N^{M^3}_{M^1,M^2\circ g_1^j}
			=
			\sum_{j=0}^{p-1}N^{M^3\circ g_1^j}_{M^1,M^2}.
		\end{eqnarray*} 
		Thus, for any $\lambda_i\in\operatorname{Irr}(G_{M^i})$,
		$i=1,2$, Proposition~\ref{pp 4.1},
		Theorems~\ref{thm 4.3}, \ref{thm 25}(2)
		and Theorem~\ref{thm 3.4} give
		\begin{eqnarray}
			\sum_{j=0}^{p-1}
			N^{M^3}_{M^1\circ g_2^j,M^2}
			=
			\frac{1}{p}
			\sum_{\lambda_3\in
				\operatorname{Irr}(G_{M^3})}
			\sum_{t\in G}\sum_{W\in\mathcal R(t)}
			\sum_{\lambda\in\Lambda_{G_W, \alpha_{W}}}
			\frac{
				S_{M^1_{\lambda_1},W_\lambda}
				S_{M^2_{\lambda_2},W_\lambda}
				\overline{S_{M^3_{\lambda_3},W_\lambda}}
			}{S_{V^G,W_\lambda}}.\label{pp5.11 1}
		\end{eqnarray}
		By Theorem~\ref{thm 3.6}, a nonzero term
		requires $t\in G_{M^1}\cap G_{M^2}=\{1\}$
		and $g_1,g_2\in G_W$. Hence $G_W=G$.
		Corollary~\ref{cor 3.7} eliminates the terms
		with $[\alpha_W]\neq1$. For the remaining
		terms, Lemma~\ref{lemma 3.5} and
		Theorem~\ref{thm 3.6} yield
		\begin{eqnarray*}
			S_{M^i_{\lambda_i},W_\lambda}
			&=&
			\frac{\lambda(g_i^{-1})}{p}S_{M^i,W}
			\quad \text{for}\,i=1,2,3,\\
			S_{V^G,W_\lambda}
			&=&
			\frac{1}{|G|}S_{V,W}.
		\end{eqnarray*}
		The character factors cancel because
		$g_3=g_1g_2$.
		Therefore, we have
		\begin{eqnarray*}
			\sum_{j=0}^{p-1}
			N^{M^3}_{M^1\circ g_2^j,M^2}
			&=&
			\frac{|G|}{p^4}
			\sum_{\substack{W\in\mathcal R_G(1)\\
					[\alpha_W]=1}}
			\sum_{\lambda_3\in
				\operatorname{Irr}(G_{M^3})}
			\sum_{\lambda\in\operatorname{Irr}(G)}
			\frac{S_{M^1,W}S_{M^2,W}
				\overline{S_{M^3,W}}}{S_{V,W}}\\
			&=&
			p\sum_{W\in\mathcal W_+}
			\frac{S_{M^1,W}S_{M^2,W}
				\overline{S_{M^3,W}}}{S_{V,W}}.
		\end{eqnarray*}
		It concludes the proof.
	\end{proof}

	We use the fusion ring of twisted modules. For each $g\in G$, set
	\begin{eqnarray}
		R_g=\bigoplus_{M\in\mathcal M(g)}\mathbb C[M],
		\quad
		R=\bigoplus_{g\in G}R_g.\label{5.2 1}
	\end{eqnarray}
	The fusion product defines
	\begin{eqnarray*}
		[M][N]=\sum_{P\in\mathcal M(gh)}N^P_{M,N}[P]
		\quad\text{for }M\in\mathcal M(g),\ N\in\mathcal M(h).
	\end{eqnarray*}
	It is associative, has unit $[V]$, and satisfies
	$R_gR_h\subseteq R_{gh}$ by the tensor category
	structure of twisted modules (cf. \cite{dlxy,k1,k2}).
	
	The following lemma gives a basis for each $R_g$.
	
	\bl{lem 5.12}
	Let $g\in G\setminus\{1\}$ and set
	\begin{eqnarray}
		S^{(g)}
		=
		\bigl(S_{M,W}\bigr)_{
			M\in\mathcal M(g),\,W\in\mathcal M(1,g)}.\label{5.2 2}
	\end{eqnarray}
	Then $S^{(g)}$ is unitary. For
	$W\in\mathcal M(1,g)$ and $i\in\mathbb Z/p\mathbb Z$,
	set
	\begin{eqnarray*}
		E_W^{g^i}
		=
		S_{V,W}
		\sum_{M\in\mathcal M(g^i)}
		\overline{S_{M,W}}[M]
		\quad \text{for}\,\, i\neq0,
	\end{eqnarray*}
	and set
	\begin{eqnarray*}
		E_D^1
		=
		S_{V,D}
		\sum_{U\in\mathcal M(1)}
		\overline{S_{U,D}}[U]
		\quad \text{for}\,\,D\in\mathcal M(1).
	\end{eqnarray*}
	For $W\in\mathcal M(1,g)$, write
	$E_W^{g^0}=E_W^1$. Then
	\begin{eqnarray}
		[M]
		=
		\sum_{W\in\mathcal M(1,g)}
		\frac{S_{M,W}}{S_{V,W}}E_W^g
		\quad \text{for}\,\,M\in\mathcal M(g) \label{5.2 3}
	\end{eqnarray}
	and
	\begin{eqnarray}
		E_D^1E_W^{g^i}
		=
		\delta_{D,W}E_W^{g^i},
		\quad
		E_W^{g^i}E_W^{g^j}
		=
		E_W^{g^{i+j}}.\label{5.2 4}
	\end{eqnarray}
	In particular, $\{E_W^g\mid W\in\mathcal M(1,g)\}$
	is a basis of $R_g$.
	\el
	
	\begin{proof}
		For $g\in G\setminus\{1\}$ and $M,P\in\mathcal M(g)$,
		the twisted Verlinde formula
		\cite{dl}
		(see also \cite{js}) gives
		\begin{eqnarray*}
			\delta_{M,P}=N^P_{M,V}
			=
			\sum_{W\in\mathcal M(1,g)}
			\frac{S_{M,W}S_{V,W}\overline{S_{P,W}}}
			{S_{V,W}}
			=
			\sum_{W\in\mathcal M(1,g)}
			S_{M,W}\overline{S_{P,W}}.
		\end{eqnarray*}
		On the other hand, by \cite{dlm3} we have $|\mathcal M(g)|=|\mathcal M(1,g)|$.
		Thus $S^{(g)}$ is unitary, and
		\begin{eqnarray*}
			\sum_{M\in\mathcal M(g)}
			\overline{S_{M,W}}S_{M,D}
			=
			\delta_{W,D},
		\end{eqnarray*}
		where $W,D\in\mathcal M(1,g)$.
		
		Fix $M\in \mathcal M(g)$, we have
		\begin{eqnarray*}
			\sum_{W\in\mathcal M(1,g)}
			\frac{S_{M,W}}{S_{V,W}}E_W^g
			&=&
			\sum_{P\in\mathcal M(g)}
			\left(
			\sum_{W\in\mathcal M(1,g)}
			S_{M,W}\overline{S_{P,W}}
			\right)[P]\\
			&=&
			\sum_{P\in\mathcal M(g)}\delta_{M,P}[P]\\
			&=&
			[M].
		\end{eqnarray*}
		For $i\neq0$, $D\in \mathcal M(1)$ and $W\in \mathcal M(1,g)$, by the twisted Verlinde formula
		\cite{dl}
		(see also \cite{js}), we have
		\begin{eqnarray*}
			E_D^1E_W^{g^i}
			&=&
			S_{V,D}S_{V,W}
			\sum_{P\in\mathcal M(g^i)}
			\sum_{T\in\mathcal M(1,g)}
			\frac{\overline{S_{P,T}}}{S_{V,T}}
			\left(\sum_{U\in\mathcal M(1)}
			\overline{S_{U,D}}S_{U,T}\right)
			\left(\sum_{N\in\mathcal M(g^i)}
			\overline{S_{N,W}}S_{N,T}\right)[P]\\
			&=&
			S_{V,D}S_{V,W}
			\sum_{P\in\mathcal M(g^i)}
			\sum_{T\in\mathcal M(1,g)}
			\frac{\overline{S_{P,T}}}{S_{V,T}}
			\delta_{D,T}\delta_{W,T}[P]\\
			&=&
			\delta_{D,W}E_W^{g^i}.
		\end{eqnarray*}
		Similarly, for $i,j\neq0$ and $W\in \mathcal M(1,g)$, we obtain
		\begin{eqnarray*}
			E_W^{g^i}E_W^{g^j}
			&=&
			S_{V,W}^{\,2}
			\sum_{P\in\mathcal M(g^{i+j})}
			\sum_{T\in\mathcal M(1,g)}
			\frac{\overline{S_{P,T}}}{S_{V,T}}
			\left(\sum_{M\in\mathcal M(g^i)}
			\overline{S_{M,W}}S_{M,T}\right)
			\left(\sum_{N\in\mathcal M(g^j)}
			\overline{S_{N,W}}S_{N,T}\right)[P]\\
			&=&
			S_{V,W}
			\sum_{P\in\mathcal M(g^{i+j})}
			\overline{S_{P,W}}[P]\\
			&=&
			E_W^{g^{i+j}}.
		\end{eqnarray*}
		This completes the proof.
	\end{proof}
	
	The following lemma describes the effect of conjugation on the $S$-matrix.
	\bl{lem 5.13}
	Let $g,h\in G$, $M\in\mathcal M(g)$ and
	$W\in\mathcal M(1;g,h)$. Set
	\begin{eqnarray*}
		B_W(g,h)=\frac{\alpha_W(g,h)}{\alpha_W(h,g)}.
	\end{eqnarray*}
	Then we have
	\begin{eqnarray*}
		S_{M\circ h,W}=B_W(g,h)^{-1}S_{M,W}.
	\end{eqnarray*}
	\el
	
	\begin{proof}
		Let $g,h\in G$, $M\in\mathcal M(g)$ and
		$W\in\mathcal M(1,g)\cap\mathcal M(1,h)$.
		Take a homogeneous $v\in V$ and $\tau\in\mathbb H$
		and write $q=e^{2\pi\sqrt{-1}\tau}$.
		By the definition of trace function and 
		$Y_{M\circ h}(v,z)=Y_M(hv,z)$, we have
		\begin{eqnarray}
			Z_{M\circ h}(v,(g,1),\tau)
			&=&
			\operatorname{tr}_{M\circ h}
			o_{M\circ h}(v)q^{L(0)-\frac{c}{24}}\notag\\
			&=&
			\operatorname{tr}_{M}
			o_M(hv)q^{L(0)-\frac{c}{24}}\notag\\
			&=&
			Z_M(hv,(g,1),\tau).\label{5.13 3}
		\end{eqnarray}
		
		By \eqref{2.15}, we obtain
		\begin{eqnarray*}
			\varphi_W(g)\varphi_W(h)
			&=&
			\alpha_W(g,h)\varphi_W(gh)\\
			&=&
			B_W(g,h)\varphi_W(h)\varphi_W(g).
		\end{eqnarray*}
		Since $\varphi_W(g^{-1})$ is a nonzero scalar
		multiple of $\varphi_W(g)^{-1}$, it follows that
		\begin{eqnarray}
			\varphi_W(h)^{-1}\varphi_W(g^{-1})\varphi_W(h)
			=
			B_W(g,h)^{-1}\varphi_W(g^{-1}).\label{5.13 1}
		\end{eqnarray}
		Moreover, \eqref{13} implies
		$
			o_W(hv)
			=
			\varphi_W(h)o_W(v)\varphi_W(h)^{-1}.
		$
		Consequently, it follows from the definition of the trace function
		and \eqref{5.13 1} that
		\begin{eqnarray}
			Z_W(hv,(1,g^{-1}),\tau)
			&=&
			\operatorname{tr}_W
			o_W(hv)\varphi_W(g^{-1})q^{L(0)-\frac{c}{24}}\notag\\
			&=&
			\operatorname{tr}_W
			\varphi_W(h)o_W(v)\varphi_W(h)^{-1}
			\varphi_W(g^{-1})q^{L(0)-\frac{c}{24}}\notag\\
			&=&
			\operatorname{tr}_W
			o_W(v)\varphi_W(h)^{-1}
			\varphi_W(g^{-1})\varphi_W(h)
			q^{L(0)-\frac{c}{24}}\notag\\
			&=&
			B_W(g,h)^{-1}Z_W(v,(1,g^{-1}),\tau).\label{5.13 2}
		\end{eqnarray}
		
	Applying Theorem~\ref{thm 13} to both sides of
	\eqref{5.13 3}, then using \eqref{5.13 2} and
	comparing the coefficients of
	$Z_W(v,(1,g^{-1}),\tau)$, we obtain
	\begin{eqnarray*}
		S_{M\circ h,W}
		=
		B_W(g,h)^{-1}S_{M,W}.
	\end{eqnarray*}
	It concludes the proof.
	\end{proof}
	
	We now prove Theorem~\ref{thm 5.2}.
	\begin{proof}[Proof of Theorem~\ref{thm 5.2}]
		Let $W\in\mathcal M(1;g_1,g_2)$. Since
		$\langle g_1,g_2\rangle=G$, we have $G_W=G$.
		By the proof of
		Corollary~\ref{cor 3.7} (cf. \cite{da,ka}), we have
		\begin{eqnarray}
			[\alpha_W]=1
			\quad\Longleftrightarrow\quad
			B_W(g_1,g_2)=1.
			\label{pp5.2 pairing}
		\end{eqnarray}
		
		By Proposition~\ref{pp 24}, for
		$U\in\mathcal M(1)$ and $N\in\mathcal M(g)$, we have $[U][N]=[N][U].$
		Hence $R_1$ commutes with $R_g$ for every $g\in G$.
		For $M\in\mathcal M(1,g_1)$ and
		$D\in\mathcal M(1,g_2)$, Lemma~\ref{lem 5.12}
		therefore gives
		\begin{eqnarray*}
			E_M^{g_1}E_D^{g_2}
			=
			(E_M^1E_M^{g_1})E_D^{g_2}
			=
			E_M^{g_1}(E_M^1E_D^{g_2})
			=
			\delta_{M,D}E_M^{g_1}E_D^{g_2}.
		\end{eqnarray*}
		
		Let $W\in\mathcal M(1;g_1,g_2)$. Since
		$g_3=g_1g_2\neq1$, Lemma~\ref{lem 5.12}
		gives an expansion with $c_T\in\mathbb C$
		\begin{eqnarray}
			E_W^{g_1}E_W^{g_2}
			=
			\sum_{T\in\mathcal M(1,g_3)}c_T E_T^{g_3}.\label{5.2 5}
		\end{eqnarray}
		For $P\in\mathcal M(1,g_3)$, associativity
		and Lemma~\ref{lem 5.12} yield
		\begin{eqnarray*}
			\delta_{P,W}E_W^{g_1}E_W^{g_2}
			=
			\bigl(E_P^1E_W^{g_1}\bigr)E_W^{g_2}
			=
			E_P^1\bigl(E_W^{g_1}E_W^{g_2}\bigr)
			=
			\sum_{T\in\mathcal M(1,g_3)}c_T\delta_{P,T}E_T^{g_3}
		\end{eqnarray*}
		Thus $c_T=0$ for $T\neq W$. Writing
		$\kappa_W(g_1,g_2):=c_W$, we obtain
		\begin{eqnarray}
			E_W^{g_1}E_W^{g_2}
			=
			\kappa_W(g_1,g_2)E_W^{g_3}.
			\label{pp5.2 kappa}
		\end{eqnarray}
		
		By Lemma~\ref{lem 5.12},
		$(E_W^{g_i})^p=E_W^1$ for $i=1,2,3$.
		Thus \eqref{pp5.2 kappa} implies
		$\kappa_W(g_1,g_2)\neq0$.
		
		Expand $[M^1]$ and $[M^2]$ by
		Lemma~\ref{lem 5.12}, use
		\eqref{pp5.2 kappa}, and compare the coefficient
		of $[M^3]$. This gives
		\begin{eqnarray}
			N^{M^3}_{M^1,M^2}
			=
			\sum_{W\in\mathcal M(1;g_1,g_2)}
			\kappa_W(g_1,g_2)
			\frac{S_{M^1,W}S_{M^2,W}
				\overline{S_{M^3,W}}}{S_{V,W}}.
			\label{pp5.2 all W}
		\end{eqnarray}
		
		We next determine the coefficients $\kappa_W(g_1,g_2)$ for
		$W\in\mathcal W_+$. Lemma~\ref{lem 5.13}
		and $B_W(g_1,g_2)^p=1$ give
		\begin{eqnarray*}
			S_{M^1\circ g_2^j,W}
			&=&
			B_W(g_1,g_2)^{-j}S_{M^1,W},\\
			\sum_{j=0}^{p-1}B_W(g_1,g_2)^{-j}
			&=&
			\begin{cases}
				p,&[\alpha_W]=1,\\
				0,&[\alpha_W]\neq1,
			\end{cases}
		\end{eqnarray*}
		where the second identity uses
		\eqref{pp5.2 pairing}.

		Summing \eqref{pp5.2 all W} with $M^1$ replaced by
		$M^1\circ g_2^j$ for $0\leq j<p$, and comparing with
		Proposition~\ref{pp 5.11} yields
		\begin{eqnarray}
			\sum_{W\in\mathcal W_+}
			(\kappa_W(g_1,g_2)-1)
			\frac{S_{M^1,W}S_{M^2,W}
				\overline{S_{M^3,W}}}{S_{V,W}}
			=
			0.\label{5.2 6}
		\end{eqnarray}
	
		Fix $D\in\mathcal W_+$. Multiplying the \eqref{5.2 6} by $S_{M^3,D}$ and summing over
		$M^3\in\mathcal M(g_3)$, we obtain
		\begin{eqnarray*}
			0
			&=&
			\sum_{W\in\mathcal W_+}
			(\kappa_W(g_1,g_2)-1)
			\frac{S_{M^1,W}S_{M^2,W}}{S_{V,W}}
			\sum_{M^3\in\mathcal M(g_3)}
			\overline{S_{M^3,W}}S_{M^3,D}\\
			&=&
			\sum_{W\in\mathcal W_+}
			(\kappa_W(g_1,g_2)-1)
			\frac{S_{M^1,W}S_{M^2,W}}{S_{V,W}}
			\delta_{W,D}\\
			&=&
			(\kappa_D(g_1,g_2)-1)
			\frac{S_{M^1,D}S_{M^2,D}}{S_{V,D}},
		\end{eqnarray*}
		where the second equality follows from
		Lemma~\ref{lem 5.12}.	
		Since each  $S^{(g_i)}$ is unitary, 
		$M^1$ and $M^2$ can be chosen with both
		$S_{M^1,D}$ and $S_{M^2,D}$ nonzero. Consequently,
		$\kappa_D(g_1,g_2)=1$.

		For $W\in\mathcal M(1;g_1,g_2)$, we define
		\begin{eqnarray*}
			E_W^{g_1}\circ g_2
			&:=&
			S_{V,W}\sum_{M\in\mathcal M(g_1)}
			\overline{S_{M,W}}[M\circ g_2]\\
			&=&
			S_{V,W}\sum_{N\in\mathcal M(g_1)}
			\overline{S_{N\circ g_2^{-1},W}}[N]\\
			&=&
			B_W(g_1,g_2)^{-1}E_W^{g_1},
		\end{eqnarray*}
		where the last equality follows from
		Lemma~\ref{lem 5.13}.
		By Proposition~\ref{pp 24},
		\begin{eqnarray}
			E_W^{g_1}E_W^{g_2}
			=
			E_W^{g_2}\bigl(E_W^{g_1}\circ g_2\bigr)
			=
			B_W(g_1,g_2)^{-1}E_W^{g_2}E_W^{g_1}.\label{5.2 7}
		\end{eqnarray}
		Thus, \eqref{5.2 7} and Lemma~\ref{lem 5.12} give
		\begin{eqnarray}
			\bigl(E_W^{g_1}E_W^{g_2}\bigr)^p
			&=&
			B_W(g_1,g_2)^{1+2+\cdots+(p-1)}
			(E_W^{g_1})^p(E_W^{g_2})^p\notag\\
			&=&
			B_W(g_1,g_2)^{\frac{p(p-1)}{2}}E_W^1.\label{5.2 8}
		\end{eqnarray}

		On the other hand, \eqref{pp5.2 kappa} implies
		\begin{eqnarray}
			\bigl(E_W^{g_1}E_W^{g_2}\bigr)^p
			=
			\kappa_W(g_1,g_2)^p E_W^1.\label{5.2 9}
		\end{eqnarray}
		Since $E_W^1\neq0$, comparing \eqref{5.2 8}
		and \eqref{5.2 9} yields
		\begin{eqnarray*}
			\kappa_W(g_1,g_2)^p
			=
			B_W(g_1,g_2)^{\frac{p(p-1)}{2}}.
		\end{eqnarray*}
		If $W\in\mathcal W_-$, then $B_W(g_1,g_2)$ is a
		nontrivial $p$-th root of unity. Hence
		\begin{eqnarray*}
			\kappa_W(g_1,g_2)
			\in
			\begin{cases}
				\{\sqrt{-1},-\sqrt{-1}\}, & p=2,\\
				\{\xi\in\mathbb C^\times\mid \xi^p=1\}, & p>2.
			\end{cases}
		\end{eqnarray*}
		This completes the proof.
	\end{proof}

	\section{Example: A Rank-one Lattice Vertex Operator Algebra}\label{sec:A1-example}
	In this section, we apply the twisted Verlinde formula established in
	Section~5 to the rank-one lattice vertex operator algebra
	$V=V_{\mathbb{Z}\alpha}$ with $\langle\alpha,\alpha\rangle=2$
	and a Klein four-group $G=\{1,a,b,c\}\cong C_2\times C_2$
	of automorphisms of $V$.
	We first describe the action of $G$ on $V$ and the associated
	projective representations on the irreducible untwisted modules.
	Using Li's $\Delta$-operator construction, we then construct the
	irreducible twisted modules and determine their stabilizers.
	The corresponding $S$-matrices are computed explicitly from the
	modular transformation properties of theta functions.
	By comparing these matrices with the $S$-operator on the extended
	Verlinde algebra, we identify the scalars $\kappa_W(g,h)$ in
	Theorem~\ref{thm 5.2}.
	These computations yield all fusion rules among the irreducible
	twisted and untwisted modules. In particular, the eight isomorphism classes
	form a group isomorphic to the quaternion group $Q_8$ under fusion.
	Throughout this section, we write $\boxtimes$ for fusion product of twisted
	$V$-modules.

	We first recall the rank-one lattice vertex operator algebra and its
	irreducible modules. Let $L=\Z\alpha$ be the even
	lattice with $\langle\alpha,\alpha\rangle=2$, and let $V_L$ denote
	the lattice vertex operator algebra associated with $L$.
	It is known from \cite{d} (see also \cite{ll}) that the irreducible
	$V_{\mathbb{Z}\alpha}$-modules are precisely
	\begin{eqnarray}
		V=V_L,\quad J=V_{L+\frac{\alpha}{2}}.\label{61}
	\end{eqnarray} 
	By \cite{dlm1,ll}, $V$ is rational, $C_2$-cofinite,
	self-dual and of CFT type.

	Let $H(n)$ be the generators of the rank-one Heisenberg algebra, and set
	$\mathcal F_x=\C[H(-1),H(-2),\ldots]e^{x\alpha}$, where $n\in\Z$ and $x\in\frac{1}{2}\Z$.
	By \cite[Section~6.5-6.6]{ll},
	the two irreducible $V_L$-modules are
	\begin{eqnarray*}
		V=V_L=\bigoplus_{n\in\Z}\mathcal F_n,\qquad
		J=V_{L+\frac{\alpha}{2}}
		=\bigoplus_{n\in\Z}\mathcal F_{n+\frac{1}{2}}.
	\end{eqnarray*}
	Set $H=\alpha(-1)\mathbf1$, $E=e^\alpha$ and $F=e^{-\alpha}$.
	We recall from \cite[Section~6.6]{ll} that
	\begin{eqnarray*}
		\left[H(0),E(0)\right]&=&2E(0),\\
		\left[H(0),F(0)\right]&=&-2F(0),\\
		\left[E(0),F(0)\right]&=&H(0).
	\end{eqnarray*}
	The lowest-weight subspace of $J$ is
	\begin{eqnarray*}
		J_{\frac{1}{4}}
		:=\{v\in J\mid L(0)v=\tfrac14v\}
		=\C e^{\frac{\alpha}{2}}\oplus\C e^{-\frac{\alpha}{2}}.
	\end{eqnarray*}
	Choose the basis vectors so that
	$E(0)e^{-\frac{\alpha}{2}}=e^{\frac{\alpha}{2}}$ and
	$F(0)e^{\frac{\alpha}{2}}=e^{-\frac{\alpha}{2}}$.
	Relative to the ordered basis
	$(e^{\frac{\alpha}{2}},e^{-\frac{\alpha}{2}})$, the matrices of
	$H(0)$, $E(0)$ and $F(0)$ are, respectively,
	\begin{eqnarray}
		\begin{pmatrix}1&0\\0&-1\end{pmatrix},\quad
		\begin{pmatrix}0&1\\0&0\end{pmatrix},\quad
		\begin{pmatrix}0&0\\1&0\end{pmatrix}.\label{ex:HEF}
	\end{eqnarray}

	For $W\in\{V,J\}$, the zero modes $H_W(0)$,
	$E_W(0)$ and $F_W(0)$ satisfy the
	$\mathfrak{sl}_2$-relations and commute with $L_W(0)$.
	Thus each weight space of
	$W$ is an $\mathfrak{sl}_2$-module. Then these
	representations integrate to an action
	$R_W:SU(2)\to\operatorname{GL}(W)$ by 
	\cite{humphreys}.
	The commutator formula
	\begin{eqnarray*}
		[x_W(0),Y_W(v,z)]
		=
		Y_W(x_V(0)v,z)
		\quad\text{for}\,x\in\mathfrak{sl}_2
	\end{eqnarray*}
	gives
	\begin{eqnarray*}
		R_W(q)Y_W(v,z)R_W(q)^{-1}
		=
		Y_W(R_V(q)v,z)
		\quad\text{for}\,q\in SU(2),\ v\in V.
	\end{eqnarray*}
	Define
	\begin{eqnarray}
		H_a=H,\quad H_b=E+F,\quad H_c= \sqrt{-1}(E-F),\label{ex:axes}
	\end{eqnarray}
	and for $g\in\{a,b,c\}$, set
	\begin{eqnarray*}
		q_g
		=
		\exp\!\left(
		\frac{\pi\sqrt{-1}}{2}
		H_g(0)\big|_{J_{\frac{1}{4}}}
		\right).
	\end{eqnarray*}
	In the fixed basis of $J_{\frac{1}{4}}\cong\mathbb C^2$,
	\begin{eqnarray*}
		H_a(0)
		&=&
		\begin{pmatrix}1&0\\0&-1\end{pmatrix},
		\quad
		H_b(0)
		=
		\begin{pmatrix}0&1\\1&0\end{pmatrix},
		\quad
		H_c(0)
		=
		\begin{pmatrix}0&\sqrt{-1}\\-\sqrt{-1}&0\end{pmatrix}.
	\end{eqnarray*}
	For each $g\in\{a,b,c\}$, the matrix $H_g(0)$
	is Hermitian and traceless, and satisfies $H_g(0)^2=I$. Hence its eigenvalues are $\pm1$, and
	\begin{eqnarray*}
		q_g
		=
		\exp\!\left(\frac{\pi\sqrt{-1}}{2}H_g(0)\right)
		=
		\sqrt{-1}\,H_g(0)
		\in SU(2).
	\end{eqnarray*}

	For each $g\in\{a,b,c\}$, choose $u_g\in SU(2)$ such that
	$\operatorname{Ad}(u_g)H=H_g$. The automorphism $R_V(u_g)$ of $V$ satisfies
	\begin{eqnarray*}
		R_V(u_g)\bigl(\alpha(-1)\mathbf1\bigr)
		=
		R_V(u_g)H
		=
		H_g.
	\end{eqnarray*}
	For each $g\in\{a,b,c\}$, take
	$\langle\alpha_g,\alpha_g\rangle=2$ and fix
	the isomorphism
	\begin{eqnarray*}
		V_{\mathbb Z\alpha_g}
		&\longrightarrow&
		V,\\
		\alpha_g(-1)\mathbf1
		&\longmapsto&
		R_V(u_g)\bigl(\alpha(-1)\mathbf1\bigr)=H_g,\\
		e^{n\alpha_g}
		&\longmapsto&
		R_V(u_g)e^{n\alpha}
		\quad\text{for}\,n\in\mathbb Z.
	\end{eqnarray*}
	In the fixed basis of $J_{\frac{1}{4}}$, the definition of $q_g$
	and \eqref{ex:HEF} give
	\begin{eqnarray}
		\begin{gathered}
			q_a=
			\begin{pmatrix}\sqrt{-1}&0\\0&-\sqrt{-1}\end{pmatrix},
			\quad
			q_b=
			\begin{pmatrix}0&\sqrt{-1}\\\sqrt{-1}&0\end{pmatrix},
			\quad
			q_c=
			\begin{pmatrix}0&-1\\1&0\end{pmatrix},\\
			q_aq_b=q_c,\quad q_bq_c=q_a,\quad q_cq_a=q_b,\quad
			q_a^2=q_b^2=q_c^2=-I.
		\end{gathered}\label{ex:q}
	\end{eqnarray}
	Thus $q_gq_h=-q_hq_g$ whenever $g,h\in\{a,b,c\}$
	are distinct.
	Consider the assignments
	\begin{eqnarray}
		a\longmapsto R_V(q_a),
		\quad
		b\longmapsto R_V(q_b),
		\quad
		c\longmapsto R_V(q_c).\label{6.1 1}
	\end{eqnarray}
	Since $H(0)|_{\mathcal F_n}=2n\operatorname{Id}$,
	\begin{eqnarray*}
		R_V(-I)\big|_{\mathcal F_n}
		=
		\exp\!\bigl(\pi\sqrt{-1}H(0)\bigr)
		\big|_{\mathcal F_n}
		=
		\exp\!\bigl(2\pi\sqrt{-1}n\bigr)
		\operatorname{Id}
		=
		\operatorname{Id}.
	\end{eqnarray*}
	Thus $R_V(-I)=\operatorname{Id}_V$. Since $R_V(-I)=\operatorname{Id}_V$, \eqref{ex:q}
	defines an action of $G$ on $V$. The action is
	faithful because its four elements act distinctly on $V_1$.

	Since $H(0)$ acts as $2n+1$ on
	$\mathcal F_{n+\frac{1}{2}}\subset J$,
	\begin{eqnarray*}
		R_J(-I)\big|_{\mathcal F_{n+\frac{1}{2}}}
		=
		\exp\!\bigl(\pi\sqrt{-1}(2n+1)\bigr)
		\operatorname{Id}
		=
		-\operatorname{Id}.
	\end{eqnarray*}
	For $g\in\{a,b,c\}$, choose
	\begin{eqnarray}\label{ex:phi}
		\varphi_V(g)=R_V(q_g),
		\quad
		\varphi_J(g)=-\sqrt{-1}R_J(q_g),
		\quad
		\varphi_W(1)=\operatorname{Id}_W
		\quad\text{for}\,W=V,J.
	\end{eqnarray}
	These operators satisfy
	\begin{eqnarray*}
		\varphi_W(g)Y_W(v,z)\varphi_W(g)^{-1}
		=
		Y_W(gv,z),
		\quad
		\varphi_W(g)^2=\operatorname{Id}_W.
	\end{eqnarray*}
	On $J_{\frac{1}{4}}$, their matrices are
	\begin{eqnarray}\label{ex:Pauli}
		P_a=
		\begin{pmatrix}1&0\\0&-1\end{pmatrix},
		\quad
		P_b=
		\begin{pmatrix}0&1\\1&0\end{pmatrix},
		\quad
		P_c=
		\begin{pmatrix}0&\sqrt{-1}\\-\sqrt{-1}&0\end{pmatrix}.
	\end{eqnarray}
	For $W\in\{V,J\}$ and $g,h\in G$, write
	\begin{eqnarray*}
		\varphi_W(g)\varphi_W(h)
		=
		\alpha_W(g,h)\varphi_W(gh).
	\end{eqnarray*}
	By Schur's lemma, $\alpha_J(g,h)$ is determined
	by restricting this identity to $J_{\frac{1}{4}}$.
	Using \eqref{ex:Pauli}, we obtain
	\begin{eqnarray*}
		P_aP_b=-P_bP_a=-\sqrt{-1}P_c,
		\quad
		P_bP_c=-P_cP_b=-\sqrt{-1}P_a,
		\quad
		P_cP_a=-P_aP_c=-\sqrt{-1}P_b.
	\end{eqnarray*}
	Together with \eqref{ex:phi}, these identities give
	\begin{eqnarray}
		&&\alpha_V(g,h)=1
		\quad\text{for }g,h\in G,\label{6.5}\\
		&&\alpha_J(g,g)=\alpha_J(1,g)=\alpha_J(g,1)=1
		\quad\text{for }g\in G,\label{6.6}\\
		&&\alpha_J(a,b)=\alpha_J(b,c)=\alpha_J(c,a)
		=-\sqrt{-1},\label{6.7}\\
		&&\alpha_J(b,a)=\alpha_J(c,b)=\alpha_J(a,c)
		=\sqrt{-1}.\label{ex:alpha}
	\end{eqnarray}
	Hence, for distinct $g,h\in\{a,b,c\}$,
	\begin{eqnarray*}
		B_J(g,h)
		=
		\frac{\alpha_J(g,h)}{\alpha_J(h,g)}
		=
		-1.
	\end{eqnarray*}
	Let $g,h\in G$ satisfy $\langle g,h\rangle=G$.
	Since $V$ and $J$ are the only irreducible
	$V$-modules and both are $G$-stable, \eqref{6.5}-\eqref{ex:alpha} give
	\begin{eqnarray*}
		\mathcal W_+=\{V\},
		\quad
		\mathcal W_-=\{J\}.
	\end{eqnarray*}
	It remains to determine $\kappa_J(g,h)$.

	We next recall Li's operators from \cite{li-twist}.
	Let $h\in V_1$ satisfy
	\begin{eqnarray*}
		L(n)h=\delta_{n,0}h,
		\quad
		h(n)h=\delta_{n,1}\langle h,h\rangle\mathbf1
		\quad\text{for}\,n\geq0.
	\end{eqnarray*}
	Suppose that $V$ is finitely generated and that $h(0)$
	acts semisimply on $V$, with eigenvalues in
	$\frac{1}{T}\mathbb Z$ for some positive integer $T$.
	Set
	\begin{eqnarray}
		\sigma_h
		&=&
		\exp\!\bigl(-2\pi\sqrt{-1}h(0)\bigr),\\
		\Delta(h,z)\label{6.12}
		&=&
		z^{h(0)}
		\exp\!\left(
		-\sum_{n=1}^{\infty}
		\frac{h(n)}{n}(-z)^{-n}
		\right).\label{6.13}
	\end{eqnarray}
	Then $\sigma_h$ is an automorphism of $V$ and
	$\sigma_h^T=1$.
	
	The following result is due to 
	\cite[Proposition~5.4]{li-twist}.
	
	\bp{pp Li Delta}
	Let $(M,Y_M)$ be an irreducible $V$-module. On the
	vector space $M$, define
	\begin{eqnarray*}
		Y_{M^{(h)}}(v,z)
		=
		Y_M\bigl(\Delta(h,z)v,z\bigr)
		\quad\text{for}\,v\in V.
	\end{eqnarray*}
	Then $M^{(h)}$ is an irreducible
	$\sigma_h$-twisted $V$-module. Moreover, every
	irreducible $\sigma_h$-twisted $V$-module is
	isomorphic to $M^{(h)}$ for some irreducible
	$V$-module $M$.
	\ep

	We now describe the twisted modules and the
	$S$-matrix entries needed for Theorem~\ref{thm 5.2}.
	For $g\in\{a,b,c\}$, regard $H_g$ as a vector in
	$V_1$ and set $h_g=\frac{1}{4}H_g$. Since
	$q_g^{-1}=-q_g$ and $R_V(-I)=\operatorname{Id}_V$,
	\begin{eqnarray*}
		\sigma_{h_g}
		=
		\exp\!\bigl(-2\pi\sqrt{-1}h_g(0)\bigr)
		=
		R_V(q_g^{-1})
		=
		R_V(q_g)
		=
		g.
	\end{eqnarray*}
	By Proposition \ref{pp Li Delta},
	the irreducible $g$-twisted modules are
	$V^{(h_g)}$ and $J^{(h_g)}$. We write
	\begin{eqnarray}\label{ex:labels}
		\begin{gathered}
			X_{g,0}=V^{(h_g)},
			\quad
			X_{g,1}=J^{(h_g)}
			\quad\text{for}\,g\in\{a,b,c\},\\
			A_r=X_{a,r},
			\quad
			B_r=X_{b,r},
			\quad
			C_r=X_{c,r}
			\quad\text{for}\,r=0,1.
		\end{gathered}
	\end{eqnarray}
	For $g=a$, we have $h_a=\frac{1}{4}H$ and
	$\langle h_a,h_a\rangle=\frac{1}{8}$.
	Using the definition of $\Delta(h,z)$ in
	\eqref{6.13} and the Heisenberg relations, we obtain
	\begin{eqnarray*}
		\Delta(h_a,z)H
		&=&
		H+\frac{1}{2}z^{-1}\mathbf1,\\
		\Delta(h_a,z)\omega
		&=&
		\omega+z^{-1}h_a
		+\frac{1}{16}z^{-2}\mathbf1.
	\end{eqnarray*}
	The module structure in
	Proposition~\ref{pp Li Delta} therefore gives
	\begin{eqnarray}\label{ex:shift}
		H^{(h_a)}(0)
		&=&
		H(0)+\frac{1}{2}\operatorname{Id},\notag\\
		L^{(h_a)}(0)
		&=&
		L(0)+\frac{1}{4}H(0)
		+\frac{1}{16}\operatorname{Id}.
	\end{eqnarray}
	
	Let $r\in\{0,1\}$ and set
	$\delta_r=\frac{2r+1}{4}$.
	For $n\in\mathbb Z$ and $m\geq0$, consider the subspace of
	$\mathcal F_{n+\frac{r}{2}}$ spanned by vectors
	$H(-k_1)\cdots H(-k_s)e^{(n+\frac{r}{2})\alpha}$
	with $k_i\geq1$ and $k_1+\cdots+k_s=m$.
	On this subspace, by \cite{ll}, we have
	\begin{eqnarray*}
		H(0)
		&=&
		(2n+r)\operatorname{Id},\\
		L(0)
		&=&
		\left(\left(n+\frac{r}{2}\right)^2+m\right)
		\operatorname{Id}.
	\end{eqnarray*}
	Thus \eqref{ex:shift} yields
	\begin{eqnarray*}
		H^{(h_a)}(0)
		&=&
		2(n+\delta_r)\operatorname{Id},\\
		L^{(h_a)}(0)
		&=&
		\bigl((n+\delta_r)^2+m\bigr)
		\operatorname{Id}.
	\end{eqnarray*}
	Conjugating $H$ to $H_g$ as above gives the same
	formulae for $X_{g,r}$, where $g=b,c$.
	Consequently, both $X_{g,0}$ and $X_{g,1}$
	have lowest weight $\frac{1}{16}$,
	whereas their $H_g^{(h_g)}(0)$-spectra are
	$2\mathbb Z+\frac{1}{2}$ and
	$2\mathbb Z+\frac{3}{2}$, respectively.
	Hence they are inequivalent.

	For $g\in\{a,b,c\}$ and $r\in\{0,1\}$,
	choose $\varphi_{X_{g,r}}(g)$ by its action on
	the eigenspaces of $H_g^{(h_g)}(0)$:
	\begin{eqnarray}\label{ex:twphi}
		\varphi_{X_{g,r}}(g)\big|_{
			\ker\left(H_g^{(h_g)}(0)-2(n+\delta_r)\operatorname{Id}\right)}
		=
		(-1)^n\operatorname{Id}
		\quad\text{for}\,n\in\mathbb Z.
	\end{eqnarray}
	Let $h\in G\setminus\langle g\rangle$. Since
	$hH_g=-H_g$, we have
	\begin{eqnarray*}
		Y_{X_{g,r}\circ h}(H_g,z)
		=
		Y_{X_{g,r}}(-H_g,z).
	\end{eqnarray*}
	Thus the $H_g(0)$-spectrum of $X_{g,r}\circ h$
	is the negative of that of $X_{g,r}$. Since
	\begin{eqnarray*}
		-\left(2\mathbb Z+\frac{1}{2}\right)
		=
		2\mathbb Z+\frac{3}{2},
	\end{eqnarray*}
	we obtain $X_{g,0}\circ h\cong X_{g,1}$ and
	$X_{g,1}\circ h\cong X_{g,0}$. On the other hand,
	\eqref{ex:twphi} shows that $g$ stabilizes each
	$X_{g,r}$. Hence $G_{X_{g,r}}=\langle g\rangle$.

	We compute the relevant $S$-matrix entries using the
	operators fixed in \eqref{ex:phi}.
	Let $\tau\in\mathbb H$, where $\mathbb H$ is the complex
	upper half-plane. Set
	$q=e^{2\pi\sqrt{-1}\tau}$ and
	$\eta(\tau)=q^{\frac{1}{24}}\prod_{m\geq1}(1-q^m)$.
	For $u,r\in\{0,1\}$, define
	\begin{eqnarray}
		\Theta_r(\tau,z)
		&=&
		\frac{1}{\eta(\tau)}
		\sum_{n\in\mathbb Z}
		q^{(n+\delta_r)^2}
		e^{4\pi\sqrt{-1}z(n+\delta_r)},
		\label{6.17}\\
		\Psi_u(\tau,z)
		&=&
		\frac{1}{\eta(\tau)}
		\sum_{n\in\mathbb Z}
		(-1)^n q^{(n+\frac{u}{2})^2}
		e^{4\pi\sqrt{-1}z(n+\frac{u}{2})}.
		\label{ex:theta}
	\end{eqnarray}
	For $g=a$, the operators in \eqref{ex:phi} satisfy
	\begin{eqnarray*}
		\varphi_V(a)\big|_{\mathcal F_n}
		=
		(-1)^n\operatorname{Id},
		\quad
		\varphi_J(a)\big|_{\mathcal F_{n+\frac{1}{2}}}
		=
		(-1)^n\operatorname{Id}
		\quad\text{for}\,n\in\mathbb Z.
	\end{eqnarray*}
	Thus $\Psi_0$ and $\Psi_1$ are the corresponding
	trace functions. The same trace function expressions hold for
	$g=b,c$, with $H$ replaced by $H_g$.
	
	Let $\tau\in\mathbb H$, $\delta\in\mathbb R$, and set
	\begin{eqnarray}
		f(x)
		=
		\exp\!\left(
		-\frac{2\pi\sqrt{-1}}{\tau}x^2
		+\frac{4\pi\sqrt{-1}z}{\tau}x
		\right).\label{6.19}
	\end{eqnarray}
	With
	\begin{eqnarray}
		\widehat f(m)
		=
		\int_{\mathbb R}f(x)e^{-2\pi\sqrt{-1}mx}\,dx,\label{6.20}
	\end{eqnarray}
	completing the square gives
	\begin{eqnarray}
		\widehat f(m)
		=
		\sqrt{\frac{\tau}{2\sqrt{-1}}}\,
		e^{\frac{2\pi\sqrt{-1}z^2}{\tau}}
		q^{\frac{m^2}{4}}e^{-2\pi\sqrt{-1}mz}.\label{6.21}
	\end{eqnarray}
	Poisson summation
	\cite[(1.8.14)]{roaw}, applied with
	$x=\delta$, gives
	\begin{eqnarray*}
		\sum_{n\in\mathbb Z}f(n+\delta)
		=
		\sum_{m\in\mathbb Z}
		e^{2\pi\sqrt{-1}m\delta}\widehat f(m).
	\end{eqnarray*}
	Substituting $\widehat f(m)$ and replacing
	$m$ by $-m$, we obtain
	\begin{eqnarray}
		&&\sum_{n\in\mathbb Z}
		\exp\!\left(
		-\frac{2\pi\sqrt{-1}}{\tau}(n+\delta)^2
		+\frac{4\pi\sqrt{-1}z}{\tau}(n+\delta)
		\right)\notag\\
		&=&
		\sqrt{\frac{\tau}{2\sqrt{-1}}}\,
		e^{\frac{2\pi\sqrt{-1}z^2}{\tau}}
		\sum_{m\in\mathbb Z}
		e^{-2\pi\sqrt{-1}m\delta}
		q^{\frac{m^2}{4}}e^{2\pi\sqrt{-1}mz}.\label{6.22}
	\end{eqnarray}
	To apply \eqref{6.22} to $\Theta_r$ in
	\eqref{6.17}, take
	$\delta=\delta_r=\frac{2r+1}{4}$.
	For $m=2n$ and $m=2n+1$, respectively, we have
	\begin{eqnarray*}
		e^{-2\pi\sqrt{-1}(2n)\delta_r}
		&=&
		(-1)^n,\\
		e^{-2\pi\sqrt{-1}(2n+1)\delta_r}
		&=&
		-\sqrt{-1}(-1)^r(-1)^n.
	\end{eqnarray*}
	Separating the even and odd terms and using the
	definitions of $\Psi_0$ and $\Psi_1$, we obtain
	\begin{eqnarray*}
		&&\sum_{m\in\mathbb Z}
		e^{-2\pi\sqrt{-1}m\delta_r}
		q^{\frac{m^2}{4}}e^{2\pi\sqrt{-1}mz}
		=
		\eta(\tau)
		\bigl(\Psi_0(\tau,z)
		-\sqrt{-1}(-1)^r\Psi_1(\tau,z)\bigr).
	\end{eqnarray*}
	Finally, the formula
	$
		\eta\left(-\frac{1}{\tau}\right)
		=
		\sqrt{-\sqrt{-1}\tau}\,\eta(\tau)
	$
	from \cite[(23.18.5)]{rw} gives
	\begin{eqnarray}\label{ex:thetaS}
		\Theta_r\left(-\frac{1}{\tau},\frac{z}{\tau}\right)
		=
		\frac{e^{\frac{2\pi\sqrt{-1}z^2}{\tau}}}{\sqrt{2}}
		\bigl(\Psi_0(\tau,z)
		-\sqrt{-1}(-1)^r\Psi_1(\tau,z)\bigr).
	\end{eqnarray}
	By the modular $S$-transformation formula for
	trace functions established in \cite{dlm3}, the coefficients
	of the $S$-transformation are independent of the choice
	of $v\in V$. We may therefore take $v=H_g$ to
	determine the coefficient that is not visible when
	$v=\mathbf1$. Indeed, $\Psi_1(\tau,0)=0$, while
	\begin{eqnarray*}
		\frac{\partial\Psi_0}{\partial z}(\tau,0)
		&=&
		0,\\
		\frac{\partial\Psi_1}{\partial z}(\tau,0)
		&=&
		\frac{4\pi\sqrt{-1}}{\eta(\tau)}
		\left(q^{\frac{1}{4}}
		+O\!\left(q^{\frac{9}{4}}\right)\right)
		\neq0.
	\end{eqnarray*}
	Thus \eqref{ex:thetaS} determines both columns of
	the $S$-matrix:
	\begin{eqnarray}
		S^{(g)}
		=
		\bigl(S_{X_{g,r},W}\bigr)_{
			r\in\{0,1\},\,W\in\{V,J\}}
		=
		\frac{1}{\sqrt{2}}
		\begin{pmatrix}
			1&-\sqrt{-1}\\
			1&\sqrt{-1}
		\end{pmatrix}
		\quad\text{for}\,g=a,b,c.\label{ex:Sg}
	\end{eqnarray}
	By \cite{dxy2} (see also \cite{s}), the modular transformation matrix
	of $V$ is determined by
	\begin{eqnarray}
		S^{(1)}
		=
		\bigl(S_{U,W}\bigr)_{U,W\in\{V,J\}}
		=
		\frac{1}{\sqrt{2}}
		\begin{pmatrix}
			1&1\\
			1&-1
		\end{pmatrix}.\label{ex:S1}
	\end{eqnarray}
	In particular,
	$S_{V,V}=S_{V,J}=\frac{1}{\sqrt{2}}$.
	By \cite[Lemma~4.2]{djx}, the quantum dimension
	$d_W=\operatorname{qdim}_V W$ satisfies
	\begin{eqnarray}
		d_W=\frac{S_{W,V}}{S_{V,V}}
		\quad\text{for}\,W=V,J.\label{6.26}
	\end{eqnarray}
	Since \eqref{ex:S1} is symmetric and
	$S_{V,V}=S_{V,J}=\frac{1}{\sqrt{2}}$, we have
	$d_V=d_J=1$. Thus the positive normalization
	factor used below is
	\begin{eqnarray}
		D=\sqrt{d_V^2+d_J^2}=\sqrt{2},\label{6.27}
	\end{eqnarray}
	as in \cite[Theorem~10.3]{kir-equiv}.

	We now determine $\kappa_W(g,h)$ using
	Kirillov's extended Verlinde algebra
	\cite[Sections~8-10]{kir-equiv}.
	For $H=G$ or $H=\langle g\rangle$, the regularity
	of $V^H$ follows from \cite[Corollary~5.25]{cm}.
	The required $H$-crossed category of twisted
	$V$-modules and its equivariantization are
	provided by \cite[Theorems~4.15, 4.17]{mc},
	while the modularity of $\mathcal C_{V^H}$
	follows from \cite[Theorems~4.5-4.6]{h2}.
	Finally, the conditions on $V$ as an algebra
	object in $\mathcal C_{V^H}$ required by
	\cite[Theorem~4.2]{kir-equiv} are verified in
	\cite[proof of Theorem~4.15,
	(4.5)-(4.6)]{mc}.

	Recall from Section~2 that
	\begin{eqnarray*}
		\operatorname{Rep}(V)
		=
		\bigoplus_{g\in G}\mathcal C_{V,g},
		\quad
		\mathcal C_{V,1}=\mathcal C_V.
	\end{eqnarray*}
	Write $\mathsf T_g$ for the action on
	$\operatorname{Rep}(V)$ given by
	\begin{eqnarray}
		\mathsf T_gX=X\circ g^{-1}=X\circ g
		\quad\text{for}\,g\in G.\label{6.28}
	\end{eqnarray}

	We recall the definition of the extended Verlinde
	algebra from \cite[Definition~8.1]{kir-equiv}.
	
	\bd{def extended Verlinde}{\em
		Choose a set $\mathcal I$ of representatives of the
		simple objects of $\operatorname{Rep}(V)$. Its
		extended Verlinde algebra is the vector space
		\begin{eqnarray*}
			\widetilde{\mathcal V}
			=
			\bigoplus_{g\in G}
			\bigoplus_{X\in\mathcal I}
			\operatorname{Hom}_{\operatorname{Rep}(V)}
			(X,\mathsf T_gX).
		\end{eqnarray*}
		For a morphism $f:X\to \mathsf T_gX$, write $[f]$ for
		the corresponding element of
		$\widetilde{\mathcal V}$.
	}\ed

	In the extended Verlinde algebra, let
	$\xi_X=[\operatorname{id}_X]$ for a simple
	object $X$, and set
	\begin{eqnarray}
		e_{W,g}
		=
		[\varphi_W(g):W\longrightarrow \mathsf T_gW]
		\quad\text{for}\,W\in\{V,J\},\ g\in G.\label{ex:e}
	\end{eqnarray}
	By \eqref{ex:phi}, we have
	$
		\varphi_W(g)Y_W(v,z)
		=
		Y_{\mathsf T_gW}(v,z)\varphi_W(g),
	$
	so $\varphi_W(g):W\to \mathsf T_gW$ is a module homomorphism.
	In the definition of the product $\ast$
	\cite[Definition~8.5]{kir-equiv}, take
	\begin{eqnarray*}
		\lambda=\varphi_W(g)^{-1}:\mathsf T_gW\longrightarrow W.
	\end{eqnarray*}
	The resulting composition is
	\begin{eqnarray*}
		\mathsf T_h(\lambda^{-1})\varphi_W(h)
		\lambda\varphi_W(g)
		=
		\varphi_W(g)\varphi_W(h)
	\end{eqnarray*}
	as a linear map. Therefore,
	\begin{eqnarray}\label{ex:conv}
		e_{W,h}\ast e_{W,g}
		=
		\frac{1}{d_W}
		[\varphi_W(g)\varphi_W(h)]
		=
		\frac{\alpha_W(g,h)}{d_W}e_{W,gh}.
	\end{eqnarray}
	For $W\neq W'$ in $\{V,J\}$,
	$e_{W,h}\ast e_{W',g}=0$.

	Let $H=\langle g\rangle$ for $g\in\{a,b,c\}$.
	Under the isomorphism
	$V_{\mathbb Z\alpha_g}\cong V$ fixed above,
	the action of $g$ gives
	$
		V^H\cong V_{2\mathbb Z\alpha_g}.
	$
	By \cite{ll}, the irreducible
	$V^H$-modules are
	\begin{eqnarray}
		D_\ell
		=
		V_{2\mathbb Z\alpha_g+\frac{\ell}{4}\alpha_g}
		\quad\text{for}\,\ell\in\mathbb Z/8\mathbb Z.\label{ex:Dell}
	\end{eqnarray}
	By \cite{dxy2} (see also \cite{s}), we have
	\begin{eqnarray}
		S^H_{\ell,k}
		:=
		S^H_{D_\ell, D_k}
		:=
		S_{D_\ell, D_k}
		=
		\frac{1}{\sqrt{8}}
		e^{-\frac{\pi\sqrt{-1}}{4}\ell k}
		\quad\text{for}\,\ell,k\in\mathbb Z/8\mathbb Z.\label{6.31}
	\end{eqnarray}
	By \cite[(4.19) and the proof of Theorem~4.5]{h2},
	the entries in \eqref{6.31} can be expressed as
	\begin{eqnarray*}
		S^H_{\ell,k}
		=
		\frac{1}{\sqrt{8}}
		\operatorname{tr}_{D_\ell'\boxtimes D_k}
		\bigl(c_{D_k,D_\ell'}\circ c_{D_\ell',D_k}\bigr)
		\quad\text{for}\,\ell,k\in\mathbb Z/8\mathbb Z,
	\end{eqnarray*}
	where $c$ denotes the braiding in $\mathcal C_{V^H}$
	and $D_\ell'\cong D_{-\ell}$ is the contragredient
	module of $D_\ell$.
	Set $W_0=V$ and $W_1=J$. For $u,r\in\{0,1\}$ and $M\in\{W_u,X_{g,r}\}$, define
	\begin{eqnarray*}
		M_\pm=\{v\in M\mid\varphi_M(g)v=\pm v\}.
	\end{eqnarray*}
	By \eqref{ex:phi} and \eqref{ex:twphi},
	the two eigenspaces correspond to even and odd $n$,
	respectively. Separating the terms with even and odd $n$ and
	using \eqref{ex:Dell}, we obtain the following
	isomorphisms of $V^H$-modules:
	\begin{eqnarray}
		(W_u)_+
		&\cong&
		D_{2u},
		\quad
		(W_u)_-\cong D_{2u+4},
		\label{6.33}\\
		(X_{g,r})_+
		&\cong&
		D_{2r+1},
		\quad
		(X_{g,r})_-\cong D_{2r+5}.\label{ex:split}
	\end{eqnarray}

	For $\varepsilon,\delta\in\{1,-1\}$,
	\eqref{6.33}-\eqref{ex:split} gives
	\begin{eqnarray*}
		(X_{g,r})_\varepsilon
		&\cong&
		D_{2r+1+2(1-\varepsilon)},\\
		(W_u)_\delta
		&\cong&
		D_{2u+2(1-\delta)}.
	\end{eqnarray*}
	Substituting these indices into \eqref{ex:Dell}
	and using \eqref{ex:Sg}, we obtain
	\begin{eqnarray}
		S^H_{(X_{g,r})_\varepsilon,(W_u)_\delta}
		&=&
		\frac{1}{\sqrt{8}}
		e^{-\frac{\pi\sqrt{-1}}{4}
			(2r+1+2(1-\varepsilon))(2u+2(1-\delta))}
		\notag\\
		&=&
		\frac{\delta}{\sqrt{8}}
		e^{-\frac{\pi\sqrt{-1}}{2}(2r+1)u}
		\notag\\
		&=&
		\frac{\delta}{2}S^{(g)}_{X_{g,r},W_u}.\label{ex:block}
	\end{eqnarray}
	
	Let $M\in\{V,J,X_{g,0},X_{g,1}\}$ and
	$\delta\in\{1,-1\}$. Following \cite[Definition~3.1]{kir-equiv}, equip
	$M$ with the $H$-equivariant structure
	\begin{eqnarray*}
		\lambda_1=\operatorname{Id}_M,
		\quad
		\lambda_g=\delta\varphi_M(g)^{-1}:\mathsf T_gM\longrightarrow M,
	\end{eqnarray*}
	and denote the resulting object by
	$\widetilde M_\delta$. Under the equivalence with
	$\mathcal C_{V^H}$, it corresponds to the eigenspace
	$M_\delta$ defined above.
	By \cite[(8.14) and Corollary~8.15]{kir-equiv},
	Kirillov's map $\mathfrak F$ satisfies
	\begin{eqnarray}
		\mathfrak F([\widetilde M_\delta])
		=
		[\lambda_1^{-1}]+[\lambda_g^{-1}]
		=
		[\operatorname{Id}_M]+\delta[\varphi_M(g)]
		=
		\xi_M+\delta e_{M,g},\label{ex:Fmap}
	\end{eqnarray}
	where $\xi_M=[\operatorname{Id}_M]$ and
	$e_{M,g}=[\varphi_M(g):M\to \mathsf T_gM]$.

	Let $\widetilde{\mathsf s}$ be the operator on the
	extended Verlinde algebra defined in
	\cite{kir-equiv}, and set
	\begin{eqnarray*}
		\mathsf s=\frac{1}{D}\widetilde{\mathsf s},
		\quad D=\sqrt{2}.
	\end{eqnarray*}
	Since
	$
		D_H
		:=
		\frac{1}{(S^H)_{V^H,V^H}}
		=
		\sqrt{8}
		=
		|H|D,
	$
	\cite[Theorems~9.7 and 10.4]{kir-equiv} give
	\begin{eqnarray}
		\mathfrak F S^H=\mathsf s\mathfrak F.\label{6.37}
	\end{eqnarray}
	For $X\in\mathcal M(g)$, \eqref{ex:Fmap} then gives
	\begin{eqnarray*}
		\mathfrak F\bigl(S^H[\widetilde X_+]\bigr)
		=
		\mathsf s(\xi_X)+\mathsf s(e_{X,g}).
	\end{eqnarray*}

	Following \cite[Definition~8.1 and (8.1)]{kir-equiv},
	for $k,h\in H$, set
	\begin{eqnarray*}
		\widetilde{\mathcal V}_{k,h}
		=
		\bigoplus_{M\in\mathcal M(h)}
		\operatorname{Hom}_{\operatorname{Rep}(V)}(M,\mathsf T_kM).
	\end{eqnarray*}
	By \cite{kir-equiv},
	we obtain
	$
		\mathsf s\bigl(\widetilde{\mathcal V}_{k,h}\bigr)
		\subseteq
		\widetilde{\mathcal V}_{h^{-1},k}.
	$
	For $X=X_{g,r}$, we have
	\begin{eqnarray*}
		\xi_X\in\widetilde{\mathcal V}_{1,g},
		\quad
		e_{X,g}\in\widetilde{\mathcal V}_{g,g}.
	\end{eqnarray*}
	Since $g^{-1}=g$, it follows that
	\begin{eqnarray*}
		\mathsf s(\xi_X)\in\widetilde{\mathcal V}_{g,1},
		\quad
		\mathsf s(e_{X,g})\in\widetilde{\mathcal V}_{g,g}.
	\end{eqnarray*}
	As $e_{V,g},e_{J,g}\in\widetilde{\mathcal V}_{g,1}$
	and $g\neq1$, the direct sum decomposition implies
	that $\mathsf s(e_{X,g})$ has zero coefficients at
	$e_{V,g}$ and $e_{J,g}$. Thus their coefficients in
	$\mathsf s(\xi_X+\delta e_{X,g})$ are determined
	by $\mathsf s(\xi_X)$ alone.

	By \eqref{ex:Fmap} and \eqref{ex:block}, the
	coefficient of $e_{W,g}$ in
	$\mathfrak F(S^H[\widetilde X_+])$ is
	\begin{eqnarray*}
		(S^H)_{X_+,W_+}-(S^H)_{X_+,W_-}
		=
		\frac{1}{2}S^{(g)}_{X,W}
		-\left(-\frac{1}{2}S^{(g)}_{X,W}\right)
		=
		S^{(g)}_{X,W}.
	\end{eqnarray*}
	Consequently,
	\begin{eqnarray}\label{ex:comparison}
		\mathsf s(\xi_X)
		=
		\sum_{W\in\{V,J\}}S^{(g)}_{X,W}e_{W,g}
		\quad\text{for}\,X\in\mathcal M(g).
	\end{eqnarray}
	For $g=1$, the same identity follows from
	\eqref{ex:S1}, with $e_{W,1}=\xi_W$.
	
	Identifying $[X]$ with $\xi_X$ in the extended
	Verlinde algebra, we use the elements from
	Lemma~\ref{lem 5.12}:
	\begin{eqnarray}
		E_W^g
		=
		S_{V,W}\sum_{X\in\mathcal M(g)}
		\overline{S^{(g)}_{X,W}}\xi_X
		\quad\text{for}\,W\in\{V,J\},\ g\in G.\label{ex:EW}
	\end{eqnarray}

	We now relate $\kappa_W(g,h)$ to the 2-cocycle
	$\alpha_W(g,h)$ computed above.
	\bp{ex:phase-proposition}
	For the operators in \eqref{ex:phi} and the modules
	in \eqref{ex:labels}, we have
	\begin{eqnarray*}
		E_W^gE_W^h
		=
		\alpha_W(g,h)E_W^{gh}
		\quad\text{for}\,W\in\{V,J\},\ g,h\in G.
	\end{eqnarray*}
	Consequently, the coefficients in
	Theorem~$\mathrm{\ref{thm 5.2}}$ satisfy
	$\kappa_W(g,h)=\alpha_W(g,h)$. In particular,
	\begin{eqnarray*}
		\kappa_V(g,h)=1,
		\quad
		\kappa_J(a,b)=-\sqrt{-1},
		\quad
		\kappa_J(b,a)=\sqrt{-1}.
	\end{eqnarray*}
	\ep
	
	\begin{proof}
		By \eqref{ex:EW}, \eqref{ex:comparison}, and
		the column orthogonality of the matrices in
		\eqref{ex:Sg} and \eqref{ex:S1},
		\begin{eqnarray}
			\mathsf s(E_W^g)
			=
			S_{V,W}
			\sum_{U\in\{V,J\}}
			\left(
			\sum_{X\in\mathcal M(g)}
			\overline{S_{X,W}}S_{X,U}
			\right)e_{U,g}
			=
			S_{V,W}e_{W,g}.
			\label{ex:sEW}
		\end{eqnarray}
		The map $[X]\mapsto\xi_X$ preserves multiplication,
		where the product in the extended Verlinde algebra
		is defined by \cite[(8.6)]{kir-equiv}.
		For $x,y\in\widetilde{\mathcal V}$, we denote
		the product by $xy$. Since
		$\mathsf s=\frac{1}{D}\widetilde{\mathsf s}$,
		\cite[Lemma~9.2(4) and Lemma~10.8]{kir-equiv}
		give
		\begin{eqnarray*}
			\mathsf s(xy)
			=
			D\,\mathsf s(y)\ast\mathsf s(x).
		\end{eqnarray*}
		Using \eqref{ex:conv}, \eqref{ex:sEW}, and
		$S_{V,W}=\frac{d_W}{D}$, we obtain
		\begin{eqnarray*}
			\mathsf s(E_W^gE_W^h)
			&=&
			D S_{V,W}^{\,2}
			(e_{W,h}\ast e_{W,g})\\
			&=&
			\frac{D S_{V,W}^{\,2}}{d_W}
			\alpha_W(g,h)e_{W,gh}\\
			&=&
			\alpha_W(g,h)S_{V,W}e_{W,gh}\\
			&=&
			\alpha_W(g,h)\mathsf s(E_W^{gh}).
		\end{eqnarray*}
		
		By the equivalence with $\mathcal C_{V^G}$
		established above and
		\cite[Theorem~10.5]{kir-equiv},
		$\widetilde{\mathsf s}$ is invertible.
		Since $D\neq0$, so is $\mathsf s$. Hence
		\begin{eqnarray}\label{ex:kappa}
			E_W^gE_W^h
			=
			\alpha_W(g,h)E_W^{gh}.
		\end{eqnarray}
		Moreover, \eqref{ex:sEW} implies
		$E_W^{gh}\neq0$. Comparing \eqref{ex:kappa}
		with \eqref{pp5.2 kappa} therefore gives
		\begin{eqnarray*}
			\kappa_W(g,h)=\alpha_W(g,h).
		\end{eqnarray*}
		This completes the proof.
	\end{proof}

	We now determine all fusion products.
	Set $W_0=V$ and $W_1=J$, and interpret all
	subscripts modulo $2$.
	
	\bt{ex:fusion-theorem}
	For $u,v,r,s\in\mathbb Z/2\mathbb Z$ and
	$g\in\{a,b,c\}$, we have
	\begin{eqnarray}\label{ex:rules}
		W_u\boxtimes W_v
		&\cong&
		W_{u+v},\notag\\
		W_u\boxtimes X_{g,r}
		&\cong&
		X_{g,r}\boxtimes W_u
		\cong X_{g,r+u},\notag\\
		X_{g,r}\boxtimes X_{g,s}
		&\cong&
		W_{r+s+1}.
	\end{eqnarray}
	Moreover, for
	$(g,h,k)\in\{(a,b,c),(b,c,a),(c,a,b)\}$,
	\begin{eqnarray*}
		X_{g,r}\boxtimes X_{h,s}
		&\cong&
		X_{k,r+s+1},\\
		X_{h,s}\boxtimes X_{g,r}
		&\cong&
		X_{k,r+s}.
	\end{eqnarray*}
	\et
	
	\begin{proof}
		For $W_u\boxtimes W_v$, we apply
		Theorem~\ref{thm 25}(2).
		The products $W_u\boxtimes X_{g,r}$,
		$X_{g,r}\boxtimes W_u$, and
		$X_{g,r}\boxtimes X_{g,s}$ follow from
		\cite[Theorem~5.1]{dl}.
		For $g\neq h$, we use Theorem~\ref{thm 5.2}
		and Proposition~\ref{ex:phase-proposition}
		to compute $X_{g,r}\boxtimes X_{h,s}$.
		
		By Theorem~\ref{thm 25}(2) and
		\cite[Theorem~5.1]{dl}, substituting
		\eqref{ex:Sg} and \eqref{ex:S1} gives
		\begin{eqnarray}
			N^{W_t}_{W_u,W_v}
			&=&
			\frac{1}{2}\bigl(1+(-1)^{u+v+t}\bigr),
			\label{ex:NN}\\
			N^{X_{g,t}}_{W_u,X_{g,r}}
			&=&
			N^{X_{g,t}}_{X_{g,r},W_u}
			=
			\frac{1}{2}\bigl(1+(-1)^{u+r+t}\bigr),
			\label{ex:NWX}\\
			N^{W_u}_{X_{g,r},X_{g,s}}
			&=&
			\frac{1}{2}\bigl(1-(-1)^{r+s+u}\bigr).
			\label{ex:NXX}
		\end{eqnarray}
		
		Now let
		$(g,h,k)\in\{(a,b,c),(b,c,a),(c,a,b)\}$.
		Then $\langle g,h\rangle=G$ and $gh=k$.
		Since
		\begin{eqnarray*}
			G_{X_{g,r}}=\langle g\rangle,
			\quad
			G_{X_{h,s}}=\langle h\rangle,
			\quad
			G_{X_{k,t}}=\langle k\rangle,
		\end{eqnarray*}
		Using
		$\mathcal W_+=\{V\}$ and $\mathcal W_-=\{J\}$,
		Theorem~\ref{thm 5.2} and Proposition~\ref{ex:phase-proposition} give
		\begin{eqnarray*}
			N^{X_{k,t}}_{X_{g,r},X_{h,s}}
			&=&
			\frac{S_{X_{g,r},V}S_{X_{h,s},V}
				\overline{S_{X_{k,t},V}}}{S_{V,V}}
			+
			\kappa_J(g,h)
			\frac{S_{X_{g,r},J}S_{X_{h,s},J}
				\overline{S_{X_{k,t},J}}}{S_{V,J}}\\
			&=&
			\frac{1}{2}+\kappa_J(g,h)\left(-\frac{\sqrt{-1}}{2}(-1)^{r+s+t}\right)\\
			&=&
			\frac{1}{2}
			+(-\sqrt{-1})
			\left(-\frac{\sqrt{-1}}{2}(-1)^{r+s+t}\right)\\
			&=&
			\frac{1}{2}\bigl(1-(-1)^{r+s+t}\bigr).
		\end{eqnarray*}
		For the reversed product, the products of
		$S$-matrix entries are unchanged, while
		$\kappa_J(h,g)=\sqrt{-1}$. Thus
		\begin{eqnarray}
			N^{X_{k,t}}_{X_{h,s},X_{g,r}}
			=
			\frac{1}{2}
			+\sqrt{-1}
			\left(-\frac{\sqrt{-1}}{2}(-1)^{r+s+t}\right)
			=
			\frac{1}{2}\bigl(1+(-1)^{r+s+t}\bigr).
			\label{ex:Nneg}
		\end{eqnarray}
		
		In each case, precisely one irreducible module occurs,
		with multiplicity $1$, giving the asserted fusion products.
	\end{proof}

	The fusion rules above recover the multiplication in the quaternion group $Q_8$.
	\bc{ex:quaternion-corollary}
	The isomorphism classes of the eight irreducible
	twisted $V$-modules form a group isomorphic to
	$Q_8$ under fusion.
	\ec
	
	\begin{proof}
		By Theorem~\ref{ex:fusion-theorem} and \eqref{ex:q},
		the bijection
		\begin{eqnarray*}
			[V]\longmapsto I,
			\quad
			[J]\longmapsto -I,
			\quad
			[X_{g,r}]\longmapsto (-1)^{r+1}q_g
			\quad\text{for}\,g\in\{a,b,c\},\ r\in\{0,1\}
		\end{eqnarray*}
		onto $Q_8=\{\pm I,\pm q_a,\pm q_b,\pm q_c\}$
		preserves multiplication.
	\end{proof}


\begin{thebibliography}{FKRW}
		
		\bibitem [ADJR]{adjr}
		C.-R. Ai, C.-Y. Dong, X.-Y. Jiao and L. Ren, The irreducible modules and fusion rules for the parafermion vertex operator algebras, {\em Trans. Amer. Math. Soc.} {\bf 370} (2018), no.~8, 5963-5981.
		
		
		\bibitem [BK]{bk}
		B.~N. Bakalov and A.~A. Kirillov Jr., {\it Lectures on tensor categories and modular functors}, University Lecture Series, 21, Amer. Math. Soc., Providence, RI, 2001.
		
		\bibitem [BDM]{bdm}
		K. Barron, C.-Y. Dong and G. Mason, Twisted sectors for tensor product vertex operator algebras associated to permutation groups, {\em Comm. Math. Phys.} {\bf 227} (2002), no.~2, 349-384.
		
		
		
		\bibitem [BFS]{bfs}
		L. Birke, J. Fuchs and C. Schweigert, Symmetry breaking boundary conditions and WZW orbifolds, {\em Adv. Theor. Math. Phys.} {\bf 3} (1999), no.~3, 671-726.
		
		
		
		
		
		\bibitem [B]{b}
		R.~E. Borcherds, Vertex algebras, Kac-Moody algebras, and the Monster, {\em Proc. Nat. Acad. Sci. U.S.A.} {\bf 83} (1986), no.~10, 3068-3071.
		
		
		
		
		
		
		
		
		
		
		
		
		
		
		
		
		
		
		
		
		\bibitem [CM]{cm}
		S. Carnahan and M. Miyamoto, Regularity of fixed-point vertex operator subalgebras,
		arXiv:1603.05645.
		
		\bibitem [CKM]{ckm}
		T. Creutzig, S. Kanade and R.~H. McRae, Tensor categories for vertex operator superalgebra extensions, {\em Mem. Amer. Math. Soc.}  {\bf 295} (2024), no.~1472, vi+181 pp.
		
		\bibitem [Da]{da}
		A. Davies, Cocycle Twists of Algebras, Ph.D. Thesis, University of Manchester, 2014, Thesis available at http://arxiv.org/abs/1502.06101. 	
		
		
		\bibitem [DeM]{dem}
		T. Deshpande and S. Mukhopadhyay, Crossed modular categories and the Verlinde formula for twisted conformal blocks, {\em Camb. J. Math.} {\bf 11} (2023), no.~1, 159-297.
		
		
		\bibitem [DVVV]{dvvv}
		R.~H. Dijkgraaf, C. Vafa, E. Verlinde and H. Verlinde,   The operator algebra of orbifold models, {\em Comm. Math. Phys.} {\bf 123} (1989), no.~3, 485-526.
		
		
		
		
		\bibitem [D]{d}
		C.-Y. Dong, Vertex algebras associated with even lattices, {\em J. Algebra} {\bf 161} (1993), no.~1, 245-265.
		
		
		
		
		\bibitem [DJX]{djx}
		C.-Y. Dong, X.-Y. Jiao and F. Xu, Quantum dimensions and quantum Galois theory, {\em Trans. Amer. Math.} Soc. {\bf 365} (2013), no.~12, 6441-6469.
		
		
		\bibitem [DL]{dle}
		C.-Y. Dong and J. Lepowsky, {\it Generalized vertex algebras and relative vertex operators}, Progress in Mathematics, 112, Birkh\"auser Boston, Boston, MA, 1993.
		
		
		
		
		
		
		\bibitem [DLM1]{dlm1}
		C.-Y. Dong, H.-S. Li and G. Mason, Regularity of rational vertex operator algebras, {\em Adv. Math.} {\bf 132} (1997), no.~1, 148-166.
		
		
		\bibitem [DLM2]{dlm}
		C.-Y. Dong, H.-S. Li and G. Mason, Twisted representations of vertex operator algebras, {\em Math. Ann.} {\bf 310} (1998), no.~3, 571-600.
		
		\bibitem [DLM3]{dlm3}
		C.-Y. Dong, H.-S. Li and G. Mason, Modular-invariance of trace functions in orbifold theory and generalized Moonshine, {\em Comm. Math. Phys.} {\bf 214} (2000), no.~1, 1-56.
		
		
		\bibitem [DLXY]{dlxy}
		C.-Y. Dong, H.-S. Li, F. Xu and N. Yu, Fusion products of twisted modules in permutation orbifolds, {\em Trans. Amer. Math. Soc.} {\bf 377} (2024), no.~3, 1717-1760.
		
		
		\bibitem [DLin]{dl}
		C.-Y. Dong and X.-J. Lin, Twisted Verlinde formula for vertex operator algebras: the prime case, {\em Comm. Math. Phys.} {\bf 406} (2025), no.~3, Paper No. 69, 46 pp.
		
		
		\bibitem [DLN]{dln}
		C.-Y. Dong, X.-J. Lin and S.-H. Ng, Congruence property in conformal field theory, {\em Algebra Number Theory} {\bf 9} (2015), no.~9, 2121-2166.
		
		
		\bibitem [DM]{dm}
		C.-Y. Dong and G. Mason, Rational vertex operator algebras and the effective central charge, {\em Int. Math. Res. Not.} {\bf 2004}, no.~56, 2989-3008.
		
		
		
		
		
		
		
		\bibitem [DR]{dr}
		C.-Y. Dong and L. Ren, Congruence property in orbifold theory, {\em Proc. Amer. Math. Soc.} {\bf 146} (2018), no.~2, 497-506.
		
		
		
		
		\bibitem [DRX1]{drx1}
		C.-Y. Dong, L. Ren and F. Xu, On orbifold theory, {\em Adv. Math.} {\bf 321} (2017), 1-30.
		
		
		
		\bibitem [DRX2]{drx2}
		C.-Y. Dong, L. Ren and F. Xu, $S$-matrix in orbifold theory, {\em J. Algebra} {\bf 568} (2021), 139-159.
		
		
		
		
		
		\bibitem [DXY1]{dxy}
		C.-Y. Dong, F. Xu and N. Yu, $S$-matrix in permutation orbifolds, {\em J. Algebra} {\bf 606} (2022), 851-876.
		
		\bibitem [DXY2]{dxy2}
		C.-Y. Dong, F. Xu and N. Yu, Fusion products of twisted modules in permutation orbifolds: II, {\em Comm. Math. Phys.} {\bf 406} (2025), no.~9, Paper No. 224, 40 pp.
		
		
		\bibitem [DY]{dy}
		C.-Y. Dong and G. Yamskulna, Vertex operator algebras, generalized doubles and dual pairs, {\em Math. Z.} {\bf 241} (2002), no.~2, 397-423.
		
		
		
		
		\bibitem [EGNO]{egno}
		P.~I. Etingof, S. Gelaki, D.~A. Nikshych and V. Ostrik, {\it Tensor categories}, Mathematical Surveys and Monographs, 205, Amer. Math. Soc., Providence, RI, 2015.
		
		
		\bibitem [FHL]{fhl}
		I.~B. Frenkel, Y.-Z. Huang and J. Lepowsky, {\it On axiomatic approaches to vertex operator algebras and modules}, Mem. Amer. Math. Soc. {\bf 104} (1993), no.~494, {\rm viii}+64 pp.
		
		
		
		
		
		\bibitem [FLM]{flm}
		I.~B. Frenkel, J. Lepowsky and A. Meurman, {\it Vertex operator algebras and the Monster}, Pure and Applied Mathematics, 134, Academic Press, Boston, MA, 1988.
		
		
		
		
		\bibitem [H1]{h1}
		Y.-Z. Huang, Vertex operator algebras and the Verlinde conjecture, {\em Commun. Contemp. Math.} {\bf 10} (2008), no.~1, 103-154.
		
		\bibitem [H2]{h2}
		Y.-Z. Huang, Rigidity and modularity of vertex tensor categories, {\em Commun. Contemp. Math.} {\bf 10} (2008), 871-911.
		
		
		\bibitem [H3]{h3}
		Y.-Z. Huang, Intertwining operators among twisted modules associated to not-necessarily-commuting automorphisms, {\em J. Algebra} {\bf 493} (2018), 346--380.
		
		\bibitem [Hu]{humphreys}
		J.~E. Humphreys, {\it Introduction to Lie algebras and representation theory}, Graduate Texts in Mathematics, Vol. 9, Springer, New York-Berlin, 1972.
		
		
		\bibitem [HKL]{hkl}
		Y.-Z. Huang, A.~A. Kirillov Jr. and J. Lepowsky, Braided tensor categories and extensions of vertex operator algebras, {\em Comm. Math. Phys.} {\bf 337} (2015), no.~3, 1143-1159.
		
		
		\bibitem [JS]{js}
		W.-B. Jiang and J.-C. Sun, Twisted Verlinde Formula for Finite Cyclic Orbifolds of Vertex Operator Algebras, arXiv:2611.09016.
		
		
		
		\bibitem [Ka]{ka}
		G. Karpilovsky, {\it The Schur multiplier}, London Mathematical Society Monographs. New Series, 2, Oxford Univ. Press, New York, 1987.
		
		
		\bibitem [K1]{k1}
		A.~A. Kirillov Jr., Modular categories and orbifold models II, (2001), arXiv:math/0110221.
		
		
		
		
		
		\bibitem [K2]{k2}
		A.~A. Kirillov Jr., Modular categories and orbifold models, {\em Comm. Math. Phys.} {\bf 229} (2002), no.~2, 309-335.
		
		
		\bibitem [K3]{kir-equiv}
		A.~A. Kirillov Jr., On $G$-equivariant modular categories,
		arXiv:math/0401119.
		
		
		\bibitem [KO]{ko}
		A.~A. Kirillov Jr. and V. Ostrik, On a $q$-analogue of the McKay correspondence and the ADE classification of $\mathfrak {sl}_2$ conformal field theories, {\em Adv. Math.} {\bf 171} (2002), no.~2, 183-227.
		
		
		\bibitem [LL]{ll}
		J. Lepowsky and H.-S. Li, {\it Introduction to vertex operator algebras and their representations}, Progress in Mathematics, {\bf 227}, Birkh\"auser Boston, Boston, MA, 2004.
		
		
		\bibitem [Li]{li-twist}
		H.-S. Li, Local systems of twisted vertex operators, vertex operator superalgebras and twisted modules, in {\it Moonshine, the Monster, and related topics (South Hadley, MA, 1994)}, 203--236, Contemp. Math., 193, Amer. Math. Soc., Providence, RI.
		
	
		
		
		\bibitem [M]{mc}
		R.~H. McRae, Twisted modules and $G$-equivariantization in logarithmic conformal field theory, {\em Comm. Math. Phys.} {\bf 383} (2021), no.~3, 1939-2019.
		
		\bibitem [Mi]{m}
		M. Miyamoto, $C_2$-cofiniteness of cyclic-orbifold models, {\em Comm. Math. Phys.} {\bf 335} (2015), no.~3, 1279-1286.
		
		\bibitem [MT]{mt}
		M. Miyamoto and K. Tanabe, Uniform product of $A_{g,n}(V)$ for an orbifold model $V$ and $G$-twisted Zhu algebra, {\em J. Algebra} {\bf 274} (2004), no.~1, 80-96.
		
		
		
		
		\bibitem [RW]{rw}
		W.~P. Reinhardt and P.~L. Walker, Weierstrass elliptic and modular functions, in {\it NIST handbook of mathematical functions}, 569--585, U.S. Dept. Commerce, Washington, DC, 2010.
		
		
		
		
		
		
		
		\bibitem [ROAW]{roaw}
		R. Roy, F.~W.~J. Olver, R.~A. Askey and R.~S.~C. Wong, Algebraic and analytic methods, in {\it NIST handbook of mathematical functions}, 1--39, U.S. Dept. Commerce, Washington, DC, 2010.
		
		
		
		
		
		
		
		
		
		
		\bibitem [S]{s}
		J.-P. Serre, {\it A course in arithmetic}, translated from the French,
		Graduate Texts in Mathematics, No. 7, Springer, New York-Heidelberg, 1973.
		
		
		\bibitem [T]{t}
		V.~G. Turaev, {\it Homotopy quantum field theory}, EMS Tracts in Mathematics, 10, Eur. Math. Soc., Z\"urich, 2010.
		
		
		
		
		
		
		\bibitem [V]{v}
		E.~P. Verlinde, Fusion rules and modular transformations in $2$D conformal field theory, {\em Nuclear Phys. B} {\bf 300} (1988), no.~3, 360--376.
		
		
		
		
		\bibitem [X]{xf}
		F. Xu, Algebraic orbifold conformal field theories, {\em Proc. Natl. Acad. Sci. U.S.A.} {\bf 97} (2000), no.~26, 14069-14073.
		
		
		\bibitem [Xu]{xxp}
		X.-P. Xu, Intertwining operators for twisted modules of a colored vertex operator superalgebra, {\em J. Algebra} {\bf 175} (1995), no.~1, 241-273.
		
		
		\bibitem [Z]{z}
		Y.-C. Zhu, Modular invariance of characters of vertex operator algebras, {\em J. Amer. Math. Soc.} {\bf 9} (1996), no.~1, 237-302.
		
		
		
	\end{thebibliography}
\end{document}